\documentclass[reqno]{amsart}
\usepackage[T1]{fontenc}
\usepackage[utf8]{inputenc}
\usepackage{lmodern}
\usepackage{amsmath,amssymb,amsthm,amscd,mathtools}
\usepackage[margin=1in]{geometry}
\usepackage{microtype}
\usepackage{enumitem}
\usepackage{tocvsec2}
\usepackage{xcolor}
\usepackage[colorlinks,linkcolor=blue,citecolor=blue,filecolor=blue,urlcolor=blue]{hyperref}

\newtheorem{theorem}{Theorem}[section]
\newtheorem{proposition}[theorem]{Proposition}
\newtheorem{lemma}[theorem]{Lemma}
\newtheorem{corollary}[theorem]{Corollary}
\newtheorem{introtheorem}{Theorem}

\theoremstyle{definition}
\newtheorem{definition}[theorem]{Definition}
\newtheorem{example}[theorem]{Example}
\newtheorem{remark}[theorem]{Remark}
\numberwithin{equation}{section}

\newcommand{\C}{\mathbb{C}}
\newcommand{\R}{\mathbb{R}}
\newcommand{\CP}{\mathbb{P}}
\newcommand{\Osh}{\mathcal{O}}
\newcommand{\Ish}{\mathcal{I}}
\renewcommand{\Lsh}{\mathcal{L}}
\newcommand{\dd}{\mathrm{d}}
\newcommand{\pr}{\operatorname{pr}}
\newcommand{\Bl}{\operatorname{Bl}}
\newcommand{\Hom}{\operatorname{Hom}}
\newcommand{\Tor}{\operatorname{Tor}}
\newcommand{\Supp}{\operatorname{Supp}}
\newcommand{\Spec}{\operatorname{Spec}}
\newcommand{\Pf}{\operatorname{Pf}}
\newcommand{\id}{\operatorname{id}}
\newcommand{\can}{\mathrm{can}}
\newcommand{\dir}{\mathrm{rat}}

\newcommand{\pu}{\frac{\partial}{\partial u}}
\newcommand{\pv}{\frac{\partial}{\partial v}}

\title{Symplectic groupoids and cotangent models of Poisson surfaces}
\author{Adji Madjou}
\address{Department of Mathematics, Universit\'e de Sherbrooke, Sherbrooke, Quebec, Canada}
\date{}
\subjclass[2020]{53D17, 22A22, 32J25, 14J26}
\keywords{Symplectic groupoid, holomorphic Poisson surface, blow-up, Hilbert groupoid, Poisson spray, cotangent model}

\begin{document}

\begin{abstract}
We construct a holomorphic symplectic groupoid integrating an arbitrary nonzero holomorphic Poisson structure on a connected complex surface as an open subset of a single blow-up of the square of the surface along the diagonal of the degeneracy divisor, which may be singular or nonreduced. We show that this groupoid is isomorphic to the Hilbert groupoid of Matviichuk, Pym and Schedler in length one, and that it is algebraic whenever the surface and the Poisson structure are. In local coordinates, it is given by closed formulas which are holomorphic counterparts of those of Cattaneo and Felder, with a symplectic form that remains nondegenerate across the divisor, and its isotropy groups over the divisor are abelian exactly at the singular points of the divisor. On the projective plane, we realize the groupoid near its units by two cotangent models, a rational one obtained from a single displacement along the anchor in homogeneous coordinates and one defined by a holomorphic Poisson spray, and we relate them by an explicit isomorphism of local symplectic groupoids given by quadrature. Finally, we show that the targets of the two models agree near one point of the zero section if and only if the cubic defining the Poisson structure is a triple line, in which case the two models coincide near the whole zero section.
\end{abstract}

\maketitle
\settocdepth{section}
{\hypersetup{linktoc=all}\tableofcontents}

\section{Introduction}\label{YAMhuG8}

Karasev \cite{Karasev1987} and Weinstein \cite{Weinstein1987} introduced symplectic groupoids as the global objects integrating Poisson manifolds. A symplectic groupoid $G\rightrightarrows M$ carries a multiplicative symplectic form for which the source is a Poisson map, and its Lie algebroid is the cotangent bundle $T^*M$, with anchor and bracket determined by the Poisson bivector \cite{CDW1987}. The obstructions to the existence of such a groupoid were determined by Crainic and Fernandes \cite{CF2004}, and the theory was extended to holomorphic Poisson manifolds by Laurent-Gengoux, Sti\'enon and Xu \cite{LSX2009}. When a Poisson manifold is integrable, the general construction presents its symplectic groupoid as a quotient of a space of cotangent paths, in which the arrows, the structure maps and the symplectic form are rarely explicit. An explicit description is needed to compute isotropy groups, to compare integrations obtained by different methods, and to equip the groupoid with further geometric structures, such as the hyperk\"ahler metrics of \cite{Mayrand2022}.

Poisson surfaces are the first case in which this problem is nontrivial while remaining tractable. Let $X$ be a connected complex surface with a holomorphic Poisson structure $\pi$ that is not identically zero. Since $\pi$ is a section of the anticanonical bundle $\bigwedge^2TX$, it vanishes along an effective anticanonical divisor $D$, and it is nondegenerate on $X^\circ=X\setminus|D|$. Over $X^\circ$, the Poisson structure is integrated by the pair groupoid $X^\circ\times X^\circ$ with the form $\pr_1^*\omega-\pr_2^*\omega$, where $\omega=\pi^{-1}$, and the problem is to describe the arrows over $D$ and to extend the structure maps and the symplectic form across them. Since the Lie algebroid $T^*X$ is isomorphic to the sheaf $TX(-D)$ of vector fields vanishing along $D$, this extension depends on the analytic structure of $D$, and not only on its support. For example, the Poisson structures
\begin{align*}
 u\,\pu\wedge\pv\qquad\text{and}\qquad u^2\,\pu\wedge\pv
\end{align*}
on $\C^2$ have the same zero locus, whereas their isotropy groups at a point of $\{u=0\}$ are the affine group $\C\rtimes\C^*$ and the vector group $(\C^2,+)$, respectively.

This problem has been approached in several ways. Cattaneo and Felder obtained explicit formulas for the symplectic groupoids of two-dimensional real Poisson manifolds by reduction of the space of cotangent paths \cite[\S7]{CattaneoFelder2001}. Gualtieri and Li constructed the symplectic groupoids of log symplectic manifolds by blow-ups and gluing, under the assumption that the degeneracy hypersurface is smooth \cite{GL2014}, and Gualtieri, Li and Pym gave a holomorphic version of this construction, which they twisted iteratively to account for the multiplicities of a divisor $\sum_jk_jY_j$ with smooth components \cite[\S3.3]{GLP2018}. On a Poisson surface, the latter integrates the Lie algebroid $TX(-D)$ when the support of $D$ is smooth, but it does not provide a symplectic form. For the real Poisson structures $x^m\frac{\partial}{\partial x}\wedge\frac{\partial}{\partial y}$, Garmendia and Miranda obtained the source and target maps of integrations \cite{GarmendiaMiranda2026}. In the algebraic and complex analytic categories, Matviichuk, Pym and Schedler constructed, for every $n\ge1$, the Hilbert groupoid $(X,D)^{[n]}$ integrating the Poisson structure of the Hilbert scheme $X^{[n]}$ \cite{Bottacin1998}, together with its symplectic form, for an anticanonical divisor $D$ that may be singular or nonreduced \cite[Theorems 2.9 and 3.3]{MPS2025}. For $n=1$ and smooth $D$, they identify $(X,D)^{[1]}$ with an open subset of the blow-up of $X\times X$ along the diagonal of $D$, and they ask for a similarly explicit description when $D$ is singular or $n>1$ \cite[Example 2.10]{MPS2025}.

A second problem concerns a neighbourhood of the units. In the smooth category, every symplectic groupoid is modelled there on the cotangent bundle of its base, in the sense that a neighbourhood of the zero section can be identified with a neighbourhood of the units, sending the zero section to the units and the cotangent fibres into the source fibres. Such cotangent models are the setting of the local integration of Poisson manifolds by Crainic and M\u{a}rcu\c{t} \cite{CM2011}, and by Cabrera, M\u{a}rcu\c{t} and Salazar \cite{CMS2020,CMS2022}, in which a Poisson spray determines a symplectic realization and a local symplectic groupoid. Holomorphic symplectic realizations were obtained by Broka and Xu \cite{BX2022}, and explicit spray groupoids of cluster manifolds by Li and Rupel \cite{LiRupel2020}. Cotangent models are also the natural coordinates for the hyperk\"ahler metrics that Mayrand constructed near the units of a symplectic realization of a real analytic K\"ahler Poisson manifold \cite[Theorem C]{Mayrand2022}. Since the structure maps written in cotangent coordinates depend on the chosen identification, a cotangent model is useful only when it is explicit, and two models can be compared only through an explicit isomorphism. The basic compact example is the projective plane $\CP^2$, whose Poisson structures are the plane cubics \cite{Pym2018}. The derivative of the cubic provides two natural displacements along the anchor, one adding an anchor vector once to a homogeneous representative, and the other following the corresponding vector field for unit time.

These two problems lead to the following questions.
\begin{enumerate}[label=\textup{(\arabic*)}]
\item Can a holomorphic symplectic groupoid integrating $(X,\pi)$ be described by one explicit construction for an arbitrary anticanonical divisor $D$, singular or nonreduced, and is it the Hilbert groupoid $(X,D)^{[1]}$?
\item Do the formulas of Cattaneo and Felder define a holomorphic symplectic groupoid across the zero locus of an arbitrary holomorphic coefficient, and what are its isotropy groups?
\item On the projective plane, do the two natural displacements along the anchor define cotangent models of this groupoid near its units, and how are these models related?
\item When do the two cotangent models coincide?
\end{enumerate}
The goal of this paper is to answer these four questions. The first two are treated for an arbitrary Poisson surface, and the last two for the projective plane.

We now explain the results, beginning with the construction of the groupoid. Write $\delta:X\to X\times X$ for the diagonal map. The subspace $\delta(D)$ has ideal $\Ish_{\delta(D)}=\Ish_{\delta(X)}+\pr_1^{-1}\Ish_D\cdot\Osh_{X\times X}$. Consider the blow-up
\begin{align*}
 \beta:B=\Bl_{\delta(D)}(X\times X)\longrightarrow X\times X,\qquad s_B=\pr_1\circ\beta,\qquad t_B=\pr_2\circ\beta.
\end{align*}
Let $\Lsh=\Ish_{\delta(D)}\Osh_B$ be the exceptional ideal, which is invertible, and let $I_s=s_B^{-1}\Ish_D\cdot\Osh_B$ and $I_t=t_B^{-1}\Ish_D\cdot\Osh_B$. Both ideals are contained in $\Lsh$. We define
\begin{align*}
 G_D=\{b\in B:(I_s)_b=\Lsh_b=(I_t)_b\}.
\end{align*}

\begin{introtheorem}\label{YAMGP38}
The set $G_D$ is open in $B$ and is a complex manifold of dimension four. The restrictions of $s_B$ and $t_B$ are the source and target of a holomorphic symplectic groupoid $(G_D,\Omega_\pi)\rightrightarrows(X,\pi)$, which restricts to the pair groupoid over $X^\circ$ and is isomorphic to the Hilbert groupoid $(X,D)^{[1]}$. If $X$ and $\pi$ are algebraic, then $G_D$ is the analytification of a smooth algebraic symplectic groupoid.
\end{introtheorem}

The structure maps of $G_D$ are all obtained from the universal property of the blow-up. For arrows $g:x\to y$ and $h:y\to z$ of $G_D$, the three pullbacks of $\Ish_D$ by the endpoint maps coincide and generate the pullback of $\Ish_{\delta(D)}$ by $(x,z)$, so that $(h,g)\mapsto(x,z)$ lifts to $B$ with values in $G_D$. The equality of ideals defining $G_D$ thus ensures that the multiplication is defined on all composable pairs. Since the groupoid depends on the multiplicities of $D$, as the example above shows, we blow up the ideal of $\delta(D)$ and not its radical, and a single blow-up of this nonreduced centre replaces the iterated twisting of \cite{GLP2018}. The groupoid $G_D$ is source-connected, although in general it is not source-simply-connected (Proposition \ref{YAMg4o5}).

We next turn to the second question. Let $U\subset X$ be a coordinate chart $x=(u,v)$ on which $\pi|_U=f\,\pu\wedge\pv$. For $\xi=(a,b)\in\C^2$, write $J\xi=(-b,a)$ and
\begin{align*}
 \partial_\xi=-b\pu+a\pv
\end{align*}
for the derivative in the direction $J\xi$, with $a$ and $b$ held constant. On the open set $W_f=\{(x,\xi)\in U\times\C^2:x+f(x)J\xi\in U\}$, there are unique holomorphic functions $A_f$ and $C_f$ such that
\begin{align*}
 f(x+f(x)J\xi)=f(x)A_f(x,\xi),\qquad A_f=1+\partial_\xi f+fC_f
\end{align*}
(Proposition \ref{YAMMNJA}). If $f$ is a polynomial of degree at most $d$, then $A_f=1+\sum_{k=1}^{d}f^{k-1}\partial_\xi^kf/k!$ is a polynomial.

\begin{introtheorem}\label{YAMYKJ1}
Over $U$, the groupoid $G_D$ is isomorphic to the open set $H_f=\{(x,\xi)\in W_f:A_f(x,\xi)\ne0\}$ with structure maps
\begin{align*}
 s(x,\xi)&=x, & t(x,\xi)&=x+f(x)J\xi,\\
 (y,\eta)\cdot(x,\xi)&=\bigl(x,\xi+A_f(x,\xi)\eta\bigr), & (x,\xi)^{-1}&=\bigl(t(x,\xi),-\xi/A_f(x,\xi)\bigr),
\end{align*}
and symplectic form
\begin{align*}
 \Omega_f=\frac{1}{A_f}\Bigl[&-C_f\,\dd u\wedge\dd v+(1-bf_u)\,\dd u\wedge\dd a+af_u\,\dd u\wedge\dd b\\
 &-bf_v\,\dd v\wedge\dd a+(1+af_v)\,\dd v\wedge\dd b+f\,\dd a\wedge\dd b\Bigr].
\end{align*}
At a zero $x$ of $f$, the isotropy group is $\{\xi\in\C^2:1+\dd f_x(J\xi)\ne0\}$ with the product $\xi\star\eta=\xi+(1+\dd f_x(J\xi))\eta$. It is isomorphic to $(\C^2,+)$ if $\dd f_x=0$, and to $\C\rtimes\C^*$ otherwise.
\end{introtheorem}

Here $f_u$ and $f_v$ are the partial derivatives of $f$. On $\{f\ne0\}$, the parameter $\xi$, the multiplication and the factor $A_f$ agree with those of Cattaneo and Felder \cite[\S\S7.2 and 7.4]{CattaneoFelder2001}, who also define this factor on the zero locus in the real case. Theorem \ref{YAMYKJ1} shows that these formulas define a holomorphic groupoid for every holomorphic coefficient, with no restriction on its singularities, and identifies them with the charts of $G_D$. The symplectic form remains nondegenerate across the zero locus, since its Pfaffian is $-A_f^{-1}$. By the last part of the theorem, the isotropy group of $G_D$ at a point of $|D|$ is abelian exactly at the singular points of $D$, which include every point of a multiple component (Corollary \ref{YAMUXXF}). For $f=u^m$, we obtain an explicit holomorphic symplectic groupoid with $A_f=(1-bu^{m-1})^m$, whose real points form a real symplectic groupoid integrating $x^m\frac{\partial}{\partial x}\wedge\frac{\partial}{\partial y}$ with explicit multiplication and inverse (Example \ref{YAMWXLC}).

We now turn to the third question. A holomorphic Poisson structure on $\CP^2$ is given by a homogeneous cubic $F\in\C[z_0,z_1,z_2]$ \cite{Pym2018}, which we normalize so that $\pi_F=F(1,u,v)\,\pu\wedge\pv$ in the chart $z_0\ne0$, with coordinates $(u,v)=(z_1/z_0,z_2/z_0)$. We use the presentation
\begin{align*}
 T^*\CP^2=\{(z,\zeta)\in(\C^3\setminus\{0\})\times(\C^3)^*:\zeta(z)=0\}/\C^*,\qquad c\cdot(z,\zeta)=(cz,c^{-1}\zeta),
\end{align*}
with projection $\tau:T^*\CP^2\to\CP^2$, and we set
\begin{align*}
 Z_F(z,\zeta)=z+\tfrac13\,\dd F_z\times\zeta,\qquad T_F([z,\zeta])=[Z_F(z,\zeta)].
\end{align*}
The vector $\frac13\dd F_z\times\zeta$ is the image of $\zeta$ under the anchor of a Poisson structure on $\C^3\setminus\{0\}$ that lifts $\pi_F$, so that $T_F$ is the projectivization of a single displacement along the anchor. The system $\dot z=\frac13\dd F_z\times\zeta$, $\dot\zeta=0$ descends to a holomorphic Poisson spray $V_F$ on $T^*\CP^2$ (Proposition \ref{YAMpaNf}). Write $\Phi_t$ for its flow and $\omega_\can$ for the canonical symplectic form of $T^*\CP^2$.

\begin{introtheorem}\label{YAMhs0g}
There are holomorphic functions $\Delta$ and $\Lambda$ on $T^*\CP^2$, polynomial along the fibres and equal to $1$ on the zero section, with the following properties.
\begin{enumerate}[label=\textup{(\arabic*)}]
\item The open set $O_F=\{\Delta\Lambda\ne0\}$ contains the zero section and is biholomorphic to an open subset of $G_D$ that contains the units and is invariant under inversion. The induced local symplectic groupoid on $O_F$ has source $\tau$ and target $T_F$.
\item Near the zero section, there is an isomorphism $\Theta_F$ of local holomorphic symplectic groupoids from the spray groupoid of $V_F$, with source $\tau$, target $\tau\circ\Phi_1$ and symplectic form $\int_0^1\Phi_t^*\omega_\can\,\dd t$, to the local groupoid in \textup{(1)}. In particular, $T_F\circ\Theta_F=\tau\circ\Phi_1$.
\end{enumerate}
\end{introtheorem}

We call the local groupoid in (1) the rational model, since its structure maps and its symplectic form are rational functions in every affine chart (Theorem \ref{YAMCa05}). The flow of $V_F$ reduces to the scalar equation $\dot k=a(k)^{2/3}$, where $a$ is a cubic polynomial determined by $F$, and $\Theta_F$ is given by quadrature (Theorems \ref{YAMRFRu} and \ref{YAMnzqw}). The two models are therefore isomorphic. Finally, we turn to the fourth question, which asks whether they are equal.

\begin{introtheorem}\label{YAM7wZy}
Let $F\ne0$. The maps $T_F$ and $\tau\circ\Phi_1$ coincide on a neighbourhood of one point of the zero section of $T^*\CP^2$ if and only if $F=L^3$ for a linear form $L$. In this case, they coincide on a neighbourhood of the whole zero section, $\Theta_F=\id$, and the two local groupoids coincide.
\end{introtheorem}

Theorem \ref{YAM7wZy} is obtained by comparing two parametrizations of the same lines. Indeed, for every $[z,\zeta]$ with $\zeta\ne0$, the paths $t\mapsto T_F([z,t\zeta])$ and $t\mapsto\tau\Phi_t([z,\zeta])$ take values in the projective line $\CP(\ker\zeta)$ through $[z]$, so that the two models can only differ in the way this line is parametrized (Proposition \ref{YAMVGOe}). In an affine chart, the two parametrizations agree up to order two in $t$, and the term of order three of $\tau\Phi_t(x,p)-T_F(x,tp)$ is proportional to $f\mu-6\rho^2$, where $\rho=-\frac13\partial_pf$ and $\mu=\partial_p^2f$ are directional derivatives of $f$ along $Jp$ (Theorem \ref{YAMUvfJ}). Since this polynomial vanishes identically only when $f$ is the cube of an affine function, the triple lines are the only cubics for which the two targets agree. The spray itself is not a choice here, in the sense that a holomorphic Poisson spray defined near one point of the zero section whose target is $T_F$ there must be $V_F$, and $F$ is then a triple line. In the space $\CP(\operatorname{Sym}^3(\C^3)^*)\simeq\CP^9$ of plane cubics, the triple lines form the Veronese surface, which has codimension seven, and the Fermat cubic lies outside it, so that its two models are isomorphic without coinciding.

\subsection*{Organization of the paper}
In Section \ref{YAMIssD}, we fix our conventions and review blow-ups of coherent ideals and Poisson sprays. In Section \ref{YAMj4PT}, we construct the affine groupoid $H_f$ directly in a coordinate chart and compute its isotropy groups. In Section \ref{YAMTKtb}, we construct $G_D$ by blow-up and show that the groupoids $H_f$ are its charts. In Section \ref{YAM2Txx}, we identify $G_D$ with the Hilbert groupoid, show that it is algebraic, and prove Theorems \ref{YAMGP38} and \ref{YAMYKJ1}. We then construct the rational cotangent model on $\CP^2$ in Section \ref{YAMDBfz}. In Section \ref{YAM5LJF}, we solve the flow of $V_F$, compare the two models and prove Theorem \ref{YAMhs0g}. Finally, Section \ref{YAM3hBG} treats the coincidence of the two models and proves Theorem \ref{YAM7wZy}.

\subsection*{Acknowledgments}
I thank Maxence Mayrand and Yassine Ait Mohamed for useful discussions.

\section{Background and notation}\label{YAMIssD}

In this section, we fix notation and conventions. For blow-ups of coherent ideals, see \cite[\S4.1]{Fischer1976}, and for Poisson sprays, see \cite{CM2011,CMS2020}.

\subsection{Conventions}\label{YAMZW3M}
Throughout, complex manifolds are Hausdorff and second countable, all maps, functions and tensors are holomorphic, and divisors are taken with their multiplicities. In a chart $x=(u,v)$ of a complex surface, we write
\begin{align*}
 J(a,b)=(-b,a),\qquad \pi_f=f\,\pu\wedge\pv,
\end{align*}
and the map $\pi^\sharp$ is defined by $\beta(\pi^\sharp\alpha)=\pi(\alpha,\beta)$, so that, for a covector $p=(p_u,p_v)$,
\begin{align}\label{YAM4Fz6}
 \pi_f^\sharp(p)=f\,Jp=(-fp_v,fp_u).
\end{align}
We denote by $\tau$ the projection of $T^*X$ and by $p=(p_u,p_v)$ its fibre coordinates, and the tautological form and the canonical symplectic form are
\begin{align*}
 \vartheta=p_u\,\dd u+p_v\,\dd v,\qquad \omega_\can=-\dd\vartheta=\dd u\wedge\dd p_u+\dd v\wedge\dd p_v.
\end{align*}
The bivector associated with a symplectic form $\Omega$ has the matrix $[\Omega]^{-1}$. In particular, on $\{f\ne0\}$, the symplectic form of $\pi_f$ is
\begin{align}\label{YAMK7EG}
 \omega=\pi_f^{-1}=-\frac{\dd u\wedge\dd v}{f}.
\end{align}

Arrows of a groupoid $G\rightrightarrows M$ compose in the order $g:x\to y$, $h:y\to z$, $hg:x\to z$, and $G^{(r)}$ is the space of $r$-tuples of composable arrows. A form $\Omega$ on $G$ is multiplicative if $m^*\Omega=\pr_1^*\Omega+\pr_2^*\Omega$ on $G^{(2)}$. A holomorphic symplectic groupoid $(G,\Omega)$ integrates a Poisson structure $\pi$ on $M$ if its source is a Poisson map and its target is an anti-Poisson map \cite{CDW1987}. With these conventions, the pair groupoid $M\times M$ of a symplectic manifold $(M,\omega)$ carries the form $\pr_1^*\omega-\pr_2^*\omega$, where $\pr_1$ is the source.

Several of our groupoids are only defined near their units.

\begin{definition}\label{YAMHZbK}
Let $O$ be an open subset of a holomorphic groupoid $G\rightrightarrows M$ that contains the units and is invariant under inversion. The \emph{local restriction} of $G$ to $O$ is $O$ with the restricted source, target, unit and inversion, and with the multiplication restricted to $\{(h,g)\in O^{(2)}:hg\in O\}$. An isomorphism of local groupoids is a biholomorphism that intertwines the structure maps and identifies the domains of multiplication.
\end{definition}

For \cite{CattaneoFelder2001} and \cite{CMS2020}, equation and section numbers refer to the arXiv versions math/0003023v1 and 1703.04411v2.

\subsection{Density}\label{YAMoXi0}
All identities in this paper between holomorphic objects are proved on a dense open subset and extended by the following lemma.

\begin{lemma}\label{YAMd9TH}
Let $r:Y\to M$ be a holomorphic submersion and let $M^\circ\subset M$ be a dense open subset. Then $r^{-1}(M^\circ)$ is dense in $Y$. Two holomorphic maps from $Y$ to a Hausdorff space, or two holomorphic tensors on $Y$, that agree on $r^{-1}(M^\circ)$ agree everywhere.
\end{lemma}

\begin{proof}
A submersion is an open map. If $Y'\subset Y$ is a nonempty open subset, then $r(Y')$ is a nonempty open subset of $M$, so it meets $M^\circ$, and $Y'$ meets $r^{-1}(M^\circ)$. The set of points at which two continuous maps to a Hausdorff space agree is closed, and it contains a dense subset, so it is everything. For tensors, apply this to their coefficients in local charts.
\end{proof}

This lemma only gives uniqueness. Each time, the existence of a holomorphic extension is proved separately.

\subsection{Blow-ups}\label{YAM4QgT}
Let $\mathcal J$ be a nonzero coherent ideal on a complex manifold $Y$, locally generated by $a_0,\ldots,a_N$. The blow-up $\Bl_{\mathcal J}Y$ is locally the closure, with its reduced analytic structure, of the graph of $y\mapsto[a_0(y):\cdots:a_N(y)]$ over the complement of the zero set of $\mathcal J$ in $Y\times\CP^N$. It does not depend on the generators, it is proper over $Y$, and the ideal $\mathcal J\Osh_{\Bl_{\mathcal J}Y}$ is invertible \cite[\S4.1]{Fischer1976}. The chart of $\Bl_{\mathcal J}Y$ on which $a_i$ generates $\mathcal J\Osh_{\Bl_{\mathcal J}Y}$ is the part of the closure over the affine chart $\{w_i\ne0\}$ of $\CP^N$.

\begin{lemma}\label{YAMNBEj}
Let $h:S\to Y$ be a holomorphic map of complex manifolds. If the ideal $h^{-1}\mathcal J\cdot\Osh_S$ is locally generated by a non-zero-divisor, then $h$ has a unique holomorphic lift $\tilde h:S\to\Bl_{\mathcal J}Y$, and $\tilde h^{-1}(\mathcal J\Osh_{\Bl_{\mathcal J}Y})\cdot\Osh_S=h^{-1}\mathcal J\cdot\Osh_S$.
\end{lemma}

\begin{proof}
Work locally on $S$, where $h^{-1}\mathcal J\cdot\Osh_S=(e)$ with $e$ a non-zero-divisor. Write $a_i\circ h=e\,b_i$. Since $(e\,b_0,\ldots,e\,b_N)=(e)$, there are functions $c_i$ with $e=\sum_ie\,b_ic_i$, and since $e$ is a non-zero-divisor, $\sum_ib_ic_i=1$. Thus the $b_i$ have no common zero, and $s\mapsto(h(s),[b_0(s):\cdots:b_N(s)])$ is holomorphic. On the dense open set $\{e\ne0\}$, it takes values in the graph of $[a_0:\cdots:a_N]$, so everywhere it takes values in the closure of that graph. Since $S$ is reduced, it factors through the reduced analytic structure of this closure. Two lifts agree on $\{e\ne0\}$, where they are determined by $h$, and hence everywhere since the blow-up is Hausdorff. The local lifts therefore glue to a unique lift $\tilde h$. In the chart where $b_i(s)\ne0$, the exceptional ideal is generated by $a_i$, whose pullback is $e\,b_i$, a generator of $(e)$. This proves the last assertion.
\end{proof}

\subsection{Poisson sprays}\label{YAMJzQt}
For $c\in\C^*$, let $m_c(x,p)=(x,cp)$ be the fibrewise multiplication of $T^*X$. For a vector field $V$ and a biholomorphism $\varphi$, we write $\varphi^*V=(\dd\varphi)^{-1}\circ V\circ\varphi$.

\begin{definition}\label{YAME4o2}
A \emph{holomorphic Poisson spray} on $(X,\pi)$ is a holomorphic vector field $V$ on $T^*X$ such that
\begin{align}\label{YAM4hOS}
 \dd\tau(V_{(x,p)})=\pi^\sharp(p),\qquad m_c^*V=c\,V\quad\text{for all }c\in\C^*.
\end{align}
A \emph{local holomorphic Poisson spray} is a holomorphic vector field $V$ on an open set $O\subset T^*X$ with $m_c(O)\subset O$ for $0<|c|\le1$, which satisfies \eqref{YAM4hOS} on $O$ for these $c$.
\end{definition}

The second condition in \eqref{YAM4hOS} is the holomorphic version of the homogeneity condition of Crainic and M\u{a}rcu\c{t} \cite{CM2011}. In a chart, it determines the shape of a spray completely.

\begin{lemma}\label{YAMDRET}
Let $V$ be a local holomorphic Poisson spray on an open set $O$ of the form $W\times\{|p|<\varepsilon\}$ in a chart $T^*U$ with $\pi=\pi_f$. Then
\begin{align*}
 V=f(x)Jp\cdot\frac{\partial}{\partial x}+Y_x(p,p)\cdot\frac{\partial}{\partial p},
\end{align*}
where $Y_x$ is a symmetric bilinear map $\C^2\times\C^2\to\C^2$ depending holomorphically on $x\in W$. In particular, $V$ extends uniquely to a local holomorphic Poisson spray on $W\times\C^2$. The flow of $V$ satisfies
\begin{align}\label{YAM79Iq}
 \Phi^V_t(x,cp)=m_c\Phi^V_{ct}(x,p)
\end{align}
whenever both sides are defined.
\end{lemma}

\begin{proof}
The first condition in \eqref{YAM4hOS} and \eqref{YAM4Fz6} give the horizontal component $fJp$. Write the vertical component as $Y(x,p)$. Since $\dd m_c$ is the identity on the horizontal directions and multiplication by $c$ on the vertical ones, the condition $m_c^*V=cV$ reads $c^{-1}Y(x,cp)=c\,Y(x,p)$, that is, $Y(x,cp)=c^2Y(x,p)$ for $0<|c|\le1$. Expand $Y(x,p)=\sum_{n\ge0}Y_n(x,p)$ in homogeneous polynomials in $p$, convergent for $|p|<\varepsilon$. Comparing the homogeneous components of $Y(x,cp)=c^2Y(x,p)$ gives $(c^n-c^2)Y_n=0$ for all such $c$, so $Y_n=0$ for $n\ne2$. Thus $Y=Y_2$ is quadratic in $p$, and the formula defines a vector field on $W\times\C^2$ with the same two properties. For \eqref{YAM79Iq}, the condition $m_c^*V=cV$ gives $V(m_c(q))=c\,\dd m_c(V(q))$. Hence the curve $\gamma(t)=m_c\Phi^V_{ct}(x,p)$ satisfies
\begin{align*}
 \frac{\dd}{\dd t}\gamma(t)=c\,\dd m_c\bigl(V(\Phi^V_{ct}(x,p))\bigr)=V(\gamma(t)),\qquad \gamma(0)=(x,cp),
\end{align*}
and uniqueness of integral curves gives \eqref{YAM79Iq}.
\end{proof}

\section{The affine groupoid}\label{YAMj4PT}

In this section, we fix a coordinate chart and construct the groupoid $H_f$ of Theorem \ref{YAMYKJ1} directly, without blow-ups. We compute its symplectic form, its Poisson bivector and its isotropy groups, and we give explicit examples.

\subsection{The structure functions}\label{YAMJZPG}
Let $U\subset\C^2$ be a connected open set and $f\in\Osh(U)$. For $\xi=(a,b)\in\C^2$, let $\partial_\xi=-b\pu+a\pv$, with $a$ and $b$ held constant, and set
\begin{align}\label{YAMSEZ4}
 t(x,\xi)=x+f(x)J\xi,\qquad W_f=\{(x,\xi)\in U\times\C^2:t(x,\xi)\in U\}.
\end{align}
The set $W_f$ is open and contains $U\times\{0\}$. On $\{f(x)f(y)\ne0\}$, the vector $\xi=-J(y-x)/f(x)$ is the parameter of Cattaneo and Felder \cite[\S7.2]{CattaneoFelder2001}. If $y=t(x,\xi)$ and $z=t(y,\eta)$, then $z-x=f(x)J\xi+f(y)J\eta$, so the composite displacement has parameter $\xi+\frac{f(y)}{f(x)}\eta$. This forces the multiplication $(y,\eta)(x,\xi)=(x,\xi+A_f\eta)$ with $A_f=f(y)/f(x)$. We must extend this quotient across the zero locus of $f$.

\begin{proposition}\label{YAMMNJA}
If $f\not\equiv0$, there are unique holomorphic functions $A_f$ and $C_f$ on $W_f$ such that
\begin{align}\label{YAMzBms}
 f(t(x,\xi))=f(x)A_f(x,\xi),\qquad A_f=1+\partial_\xi f+fC_f.
\end{align}
Near a point $(x_0,\xi_0)$ with $f(x_0)=0$, they are given by
\begin{align}\label{YAM1rac}
 C_f(x,\xi)=\int_0^1(1-\theta)\,(\partial_\xi^2f)\bigl(x+\theta f(x)J\xi\bigr)\,\dd\theta.
\end{align}
They satisfy $A_f(x,0)=1$, $C_f(x,0)=0$, and $A_f(x,\xi)=1+\dd f_x(J\xi)$ if $f(x)=0$. If $f$ is a polynomial of degree at most $d$, then
\begin{align}\label{YAMjP4M}
 A_f=1+\sum_{k=1}^{d}\frac{f^{k-1}}{k!}\,\partial_\xi^kf,\qquad C_f=\sum_{k=2}^{d}\frac{f^{k-2}}{k!}\,\partial_\xi^kf.
\end{align}
For $f\equiv0$, we set $A_f=1$ and $C_f=0$.
\end{proposition}

\begin{proof}
On the open set $\{f(x)\ne0\}$ of $W_f$, the identities \eqref{YAMzBms} force
\begin{align*}
 A_f=\frac{f(t(x,\xi))}{f(x)},\qquad C_f=\frac{f(t(x,\xi))-f(x)-f(x)\partial_\xi f(x)}{f(x)^2}.
\end{align*}
Let $(x_0,\xi_0)\in W_f$ with $f(x_0)=0$. Then $t(x_0,\xi_0)=x_0$. Choose a convex ball $P$ with closure in $U$ and centre $x_0$, and a neighbourhood $N$ of $(x_0,\xi_0)$ on which $x$ and $t(x,\xi)$ lie in $P$. For $(x,\xi)\in N$, the segment from $x$ to $t(x,\xi)$ lies in $P$, and Taylor's formula with integral remainder along it gives
\begin{align*}
 f(t(x,\xi))=f(x)+f(x)\,\partial_\xi f(x)+f(x)^2\int_0^1(1-\theta)\,(\partial_\xi^2f)\bigl(x+\theta f(x)J\xi\bigr)\,\dd\theta,
\end{align*}
since the derivative of $\theta\mapsto f(x+\theta f(x)J\xi)$ is $f(x)\,(\partial_\xi f)(x+\theta f(x)J\xi)$. The integrand is holomorphic in $(x,\xi)$ and bounded uniformly in $\theta\in[0,1]$ on compact subsets of $N$, so the integral \eqref{YAM1rac} is holomorphic on $N$, and it satisfies \eqref{YAMzBms} there. The projection $W_f\to U$ is a submersion and $\{f\ne0\}$ is dense in $U$, since $f\not\equiv0$ and $U$ is connected. By Lemma \ref{YAMd9TH}, the extensions are unique and agree with each other and with the quotients above on overlaps. They therefore glue to holomorphic functions on $W_f$. The values at $\xi=0$ and at $f(x)=0$ follow from \eqref{YAM1rac}. If $f$ is a polynomial of degree at most $d$, the Taylor expansion of $k\mapsto f(x+kf(x)J\xi)$ at $k=0$ is finite, and evaluating it at $k=1$ gives
\begin{align*}
 f(t(x,\xi))=\sum_{k=0}^d\frac{f(x)^k}{k!}\,\partial_\xi^kf(x),
\end{align*}
which is \eqref{YAMjP4M} after division by $f(x)$ and $f(x)^2$ on $\{f\ne0\}$, and everywhere by Lemma \ref{YAMd9TH}.
\end{proof}

The groupoid structure of $H_f$ rests on the following multiplicativity of $A_f$.

\begin{lemma}\label{YAM9DZH}
Let $(x,\xi)$ and $(y,\eta)$ be points of $W_f$ with $y=t(x,\xi)$, and let $A=A_f(x,\xi)$. Then $(x,\xi+A\eta)\in W_f$ and
\begin{align}\label{YAM7Fx6}
 A_f(x,\xi+A\eta)=A_f(x,\xi)\,A_f(y,\eta).
\end{align}
\end{lemma}

\begin{proof}
If $f\equiv0$, all factors are $1$. Otherwise, let $z=t(y,\eta)\in U$. By \eqref{YAMzBms},
\begin{align*}
 z=x+f(x)J\xi+f(y)J\eta=x+f(x)J\xi+f(x)AJ\eta=t(x,\xi+A\eta),
\end{align*}
so $(x,\xi+A\eta)\in W_f$. Applying \eqref{YAMzBms} three times gives
\begin{align*}
 f(x)A_f(x,\xi+A\eta)=f(z)=f(y)A_f(y,\eta)=f(x)A\,A_f(y,\eta).
\end{align*}
The set of pairs $((x,\xi),(y,\eta))$ under consideration is an open subset of $U\times\C^4$ in the coordinates $(x,\xi,\eta)$, and its projection to $x$ is a submersion. We may cancel $f(x)$ on the dense open subset $\{f(x)\ne0\}$, and Lemma \ref{YAMd9TH} gives \eqref{YAM7Fx6} everywhere.
\end{proof}

\subsection{The affine groupoid}\label{YAMmqSF}

\begin{proposition}\label{YAMDGX0}
The open set
\begin{align*}
 H_f=\{(x,\xi)\in W_f:A_f(x,\xi)\ne0\}
\end{align*}
is a holomorphic groupoid over $U$ with source $s(x,\xi)=x$, target $t$ given by \eqref{YAMSEZ4}, unit $\varepsilon(x)=(x,0)$, and
\begin{align}\label{YAMQ6c1}
 \iota(x,\xi)=\Bigl(t(x,\xi),-\frac{\xi}{A_f(x,\xi)}\Bigr),\qquad (y,\eta)\cdot(x,\xi)=\bigl(x,\xi+A_f(x,\xi)\eta\bigr).
\end{align}
The multiplication is defined on all composable pairs. The form
\begin{align}
 \Omega_f=\frac{1}{A_f}\Bigl[&-C_f\,\dd u\wedge\dd v+(1-bf_u)\,\dd u\wedge\dd a+af_u\,\dd u\wedge\dd b\notag\\
 &-bf_v\,\dd v\wedge\dd a+(1+af_v)\,\dd v\wedge\dd b+f\,\dd a\wedge\dd b\Bigr]\label{YAMsuD6}
\end{align}
is symplectic and multiplicative, and
\begin{align}\label{YAMZgCS}
 \Pf[\Omega_f]=-A_f^{-1},\qquad \Omega_f=s^*\omega-t^*\omega\quad\text{on }s^{-1}(\{f\ne0\}).
\end{align}
The source is a Poisson map for $\pi_f$ and the target is anti-Poisson, so $(H_f,\Omega_f)$ integrates $(U,\pi_f)$.
\end{proposition}

\begin{proof}
If $f\equiv0$, then $H_f=U\times\C^2$ with $t=s$ and $(y,\eta)(x,\xi)=(x,\xi+\eta)$, which is the additive groupoid $T^*U$, and $\Omega_f=\dd u\wedge\dd a+\dd v\wedge\dd b$ is its canonical form. We assume $f\not\equiv0$.

We first verify the groupoid axioms. Let $g=(x,\xi)$ and $h=(y,\eta)$ be composable arrows of $H_f$, so that $y=t(g)$. By Lemma \ref{YAM9DZH}, $hg=(x,\xi+A_f(g)\eta)$ lies in $W_f$, and $A_f(hg)=A_f(g)A_f(h)\ne0$, so $hg\in H_f$. The same computation gives $t(hg)=t(h)$. For a third arrow $k=(z,\nu)$ with $z=t(h)$, both $(kh)g$ and $k(hg)$ are equal to
\begin{align*}
 \bigl(x,\xi+A_f(g)\eta+A_f(g)A_f(h)\nu\bigr),
\end{align*}
by Lemma \ref{YAM9DZH}. The units satisfy $A_f(x,0)=1$, so $g\,\varepsilon(x)=g$ and $\varepsilon(y)\,g=g$. Let $\xi'=-\xi/A_f(g)$. Then $t(y,\xi')=y-f(y)J\xi/A_f(g)=y-f(x)J\xi=x$, and Lemma \ref{YAM9DZH} applied to $g$ and $(y,\xi')$ gives
\begin{align*}
 1=A_f(x,0)=A_f\bigl(x,\xi+A_f(g)\xi'\bigr)=A_f(g)\,A_f(y,\xi').
\end{align*}
Hence $A_f(y,\xi')=A_f(g)^{-1}\ne0$, so $\iota(g)\in H_f$, and
\begin{align*}
 \iota(g)\,g=(x,\xi+A_f(g)\xi')=(x,0),\qquad g\,\iota(g)=\bigl(y,\xi'+A_f(y,\xi')\xi\bigr)=(y,0).
\end{align*}
The source is the restriction of a projection, so it is a submersion, and $t=s\circ\iota$ is a submersion since $\iota$ is an involutive biholomorphism.

We now compute the Pfaffian. Let $M=A_f[\Omega_f]$ be the matrix of the bracket in \eqref{YAMsuD6} in the coframe $(\dd u,\dd v,\dd a,\dd b)$. Then
\begin{align*}
 \Pf(M)&=M_{12}M_{34}-M_{13}M_{24}+M_{14}M_{23}\\
 &=-fC_f-(1-bf_u)(1+af_v)-abf_uf_v\\
 &=-fC_f-1+bf_u-af_v=-A_f,
\end{align*}
since $\partial_\xi f=-bf_u+af_v$. Thus $\Pf[\Omega_f]=A_f^{-2}\Pf(M)=-A_f^{-1}$, and $\Omega_f$ is nondegenerate on $H_f$.

On the open set $\{f(x)\ne0\}$ of $H_f$, we have $f(t)=fA_f\ne0$. The components $t^u=u-fb$ and $t^v=v+fa$ of the target have differentials
\begin{align*}
 \dd t^u&=(1-bf_u)\,\dd u-bf_v\,\dd v-f\,\dd b,\\
 \dd t^v&=af_u\,\dd u+(1+af_v)\,\dd v+f\,\dd a.
\end{align*}
Their exterior product is
\begin{align*}
 \dd t^u\wedge\dd t^v={}&(1+af_v-bf_u)\,\dd u\wedge\dd v+f(1-bf_u)\,\dd u\wedge\dd a+faf_u\,\dd u\wedge\dd b\\
 &-fbf_v\,\dd v\wedge\dd a+f(1+af_v)\,\dd v\wedge\dd b+f^2\,\dd a\wedge\dd b,
\end{align*}
and $1+af_v-bf_u=A_f-fC_f$. By \eqref{YAMK7EG},
\begin{align*}
 s^*\omega-t^*\omega=-\frac{\dd u\wedge\dd v}{f}+\frac{\dd t^u\wedge\dd t^v}{fA_f},
\end{align*}
whose $\dd u\wedge\dd v$ coefficient is $-\frac1f+\frac{A_f-fC_f}{fA_f}=-\frac{C_f}{A_f}$, and whose other coefficients are those of \eqref{YAMsuD6}. This proves \eqref{YAMZgCS} on $s^{-1}(\{f\ne0\})$. On this set, $\Omega_f$ is closed. Let $g$ and $h$ be composable arrows with $s(g)\in\{f\ne0\}$. Then $s(hg)=s(g)$, $t(hg)=t(h)$ and $s(h)=t(g)$, so
\begin{align*}
 m^*\Omega_f=s(g)^*\omega-t(h)^*\omega=\bigl(s(h)^*\omega-t(h)^*\omega\bigr)+\bigl(s(g)^*\omega-t(g)^*\omega\bigr)=\pr_1^*\Omega_f+\pr_2^*\Omega_f.
\end{align*}
The space $H_f^{(2)}$ is open in $U\times\C^4$ in the coordinates $(x,\xi,\eta)$, and its projection to $x$ is a submersion. Lemma \ref{YAMd9TH} extends closedness and multiplicativity to $H_f$ and $H_f^{(2)}$.

Finally, the matrix
\begin{align*}
 [\Pi_f]=\begin{pmatrix}0&f&-1-af_v&-bf_v\\-f&0&af_u&-1+bf_u\\1+af_v&-af_u&0&-C_f\\bf_v&1-bf_u&C_f&0\end{pmatrix}
\end{align*}
satisfies $M[\Pi_f]=A_fI_4$, which is checked entry by entry using \eqref{YAMzBms}. Hence $[\Pi_f]=[\Omega_f]^{-1}$ is the Poisson bivector of $\Omega_f$. Its $(1,2)$ entry gives $\{u,v\}=f$, so the source is Poisson. Writing $\{\phi,\psi\}=\dd\phi^{\mathsf T}[\Pi_f]\,\dd\psi$ in the basis $(u,v,a,b)$, we get $[\Pi_f]\dd t^v=(0,0,0,A_f)^{\mathsf T}$, hence $\{t^u,t^v\}=-fA_f=-f(t)$, so the target is anti-Poisson.
\end{proof}

\subsection{Isotropy groups and examples}\label{YAMQ6c2}
At a zero of $f$, every arrow is a loop.

\begin{proposition}\label{YAMTY9G}
Let $x\in U$ with $f(x)=0$. The source fibre $s^{-1}(x)$ of $H_f$ is the isotropy group
\begin{align*}
 H_x=\{\xi\in\C^2:1+\dd f_x(J\xi)\ne0\},\qquad \xi\star\eta=\xi+\bigl(1+\dd f_x(J\xi)\bigr)\eta,
\end{align*}
where $\xi\star\eta$ is the product of $(x,\eta)$ and $(x,\xi)$. It is isomorphic to $(\C^2,+)$ if $\dd f_x=0$, and to the affine group $\C\rtimes\C^*$ otherwise. \end{proposition}

\begin{proof}
If $f(x)=0$, then $t(x,\xi)=x$ for every $\xi$, and $A_f(x,\xi)=1+\dd f_x(J\xi)$ by Proposition \ref{YAMMNJA}. The product follows from \eqref{YAMQ6c1}. If $\dd f_x=0$, it is the addition of $\C^2$. Otherwise, the linear form $\lambda=\dd f_x\circ J$ is nonzero. Choose $e\in\C^2$ with $\lambda(e)=1$ and $e'\in\ker\lambda$, and write $\xi=\alpha e'+(\varrho-1)e$, so that $1+\lambda(\xi)=\varrho$. The product becomes
\begin{align*}
 (\alpha,\varrho)\star(\alpha',\varrho')=(\alpha+\varrho\alpha',\varrho\varrho'),
\end{align*}
which is the group of affine maps $w\mapsto\varrho w+\alpha$ of $\C$.
\end{proof}

The two groups are not isomorphic, since only the first one is abelian. At the level of Lie algebras, this dichotomy depends only on the divisor and holds for every integration.

\begin{corollary}\label{YAMUXXF}
Let $(X,\pi)$ be a Poisson surface with $\pi\not\equiv0$ and zero divisor $D$, and let $G$ be a holomorphic symplectic groupoid integrating $(X,\pi)$. The isotropy Lie algebra of $G$ at $x\in|D|$ is abelian if and only if $x$ is a singular point of $D$. In particular, this holds at every point of a component of $D$ of multiplicity at least two. For the groupoid $G_D$ of Theorem \ref{YAMGP38}, the same holds for the isotropy groups.
\end{corollary}

\begin{proof}
Near $x$, write $\pi=f\pu\wedge\pv$, where $f$ is a local equation of $D$. The isotropy Lie algebra of $G$ at a zero $x$ of $\pi$ is the isotropy Lie algebra of the cotangent Lie algebroid, that is, $T_x^*X$ with the bracket $[\dd\phi_x,\dd\psi_x]=\dd\{\phi,\psi\}_x$. Since $f(x)=0$,
\begin{align*}
 \dd\{\phi,\psi\}_x=\dd\bigl(f(\phi_u\psi_v-\phi_v\psi_u)\bigr)_x=(\phi_u\psi_v-\phi_v\psi_u)(x)\,\dd f_x,
\end{align*}
so the bracket vanishes if and only if $\dd f_x=0$. The divisor $D$ is smooth at $x$ if and only if $f\notin\mathfrak m_x^2$, that is, $\dd f_x\ne0$. If $D=kY+D'$ near $x$ with $k\ge2$ and $x\in Y$, then $f=g^kh$ with $g(x)=0$, and $\dd f_x=0$. For $G_D$, the isotropy groups are the connected groups of Proposition \ref{YAMTY9G}, by Proposition \ref{YAMsuD7} below, and a connected Lie group is abelian if and only if its Lie algebra is.
\end{proof}

\begin{example}\label{YAMWXLC}
Let $f=u^m$ with $m\ge1$. Then $t(x,\xi)=(u(1-bu^{m-1}),v+u^ma)$, and
\begin{align*}
 f(t(x,\xi))=u^m(1-bu^{m-1})^m,\qquad A_f=(1-bu^{m-1})^m.
\end{align*}
Expanding $(1-bu^{m-1})^m$ gives
\begin{align*}
 C_f=\frac{A_f-1-\partial_\xi f}{f}=\sum_{j=2}^{m}\binom mj(-b)^ju^{j(m-1)-m},
\end{align*}
which is a polynomial since $j(m-1)-m\ge m-2\ge0$ for $j\ge2$ and $m\ge2$, and $C_f=0$ for $m=1$. The groupoid integrating $u^m\pu\wedge\pv$ is therefore
\begin{align*}
 H_f=\{(u,v,a,b)\in\C^4:bu^{m-1}\ne1\},
\end{align*}
with $t(u,v,a,b)=(u(1-bu^{m-1}),v+u^ma)$, product $(y,\eta)(x,\xi)=(x,\xi+(1-bu^{m-1})^m\eta)$, inverse $\iota(x,\xi)=(t(x,\xi),-(1-bu^{m-1})^{-m}\xi)$ and symplectic form
\begin{align*}
 \Omega_f=\frac{1}{(1-bu^{m-1})^m}\Bigl[-C_f\,\dd u\wedge\dd v+(1-mbu^{m-1})\,\dd u\wedge\dd a+mau^{m-1}\,\dd u\wedge\dd b+\dd v\wedge\dd b+u^m\,\dd a\wedge\dd b\Bigr].
\end{align*}
For $m=1$, the isotropy group at $u=0$ is $\{b\ne1\}$, isomorphic to $\C\rtimes\C^*$, and for $m\ge2$ it is $(\C^2,+)$. All these formulas have real coefficients. Their real points form a real symplectic groupoid integrating $x^m\frac{\partial}{\partial x}\wedge\frac{\partial}{\partial y}$ on $\R^2$, by Remark \ref{YAMqC79}.
\end{example}

\begin{example}\label{YAMl9B1}
For $f=uv$, Proposition \ref{YAMMNJA} gives $\partial_\xi f=au-bv$, $\partial_\xi^2f=-2ab$ and
\begin{align*}
 A_f=1+au-bv-abuv=(1+au)(1-bv),\qquad C_f=-ab.
\end{align*}
The isotropy group at the node $u=v=0$ is $(\C^2,+)$, and at the other points of $\{uv=0\}$ it is $\C\rtimes\C^*$. For the cusp $f=u^2-v^3$, we get
\begin{align*}
 \partial_\xi f=-2bu-3av^2,\qquad C_f=b^2-3va^2-fa^3,\qquad A_f=1-2bu-3av^2+fC_f.
\end{align*}
The isotropy group is $(\C^2,+)$ at the cusp point and $\C\rtimes\C^*$ at the other points of the curve.
\end{example}

\begin{remark}\label{YAMqC79}
Let $U$ be invariant under complex conjugation and let $f$ be real on $U\cap\R^2$. Then $A_f$ and $C_f$ are real on the real points of $W_f$, by \eqref{YAM1rac} and the quotient formulas in the proof of Proposition \ref{YAMMNJA}. The real points $H_f\cap\R^4$ form an open subset of $(U\cap\R^2)\times\R^2$ that is stable under all structure maps, and the restriction of $\Omega_f$ is a real symplectic form with Pfaffian $-A_f^{-1}$. By Proposition \ref{YAMDGX0}, this is a real symplectic groupoid integrating the real Poisson structure $f\frac{\partial}{\partial x}\wedge\frac{\partial}{\partial y}$ on $U\cap\R^2$.
\end{remark}

\section{The blow-up groupoid}\label{YAMTKtb}

In this section, we construct the groupoid $G_D$ of Theorem \ref{YAMGP38}. We show that it is a complex manifold covered by charts isomorphic to the affine groupoids $H_f$, we obtain its structure maps from the universal property of the blow-up, and we glue the forms $\Omega_f$.

Throughout, $X$ is a connected complex surface and $\pi\not\equiv0$ is a holomorphic Poisson structure with zero divisor $D$, which retains its multiplicities. We write $X^\circ=X\setminus|D|$ and $\omega=\pi^{-1}$ on $X^\circ$.

\subsection{The space of arrows}\label{YAMl9B2}
Let $Z=\delta(D)$, where $\delta:X\to X^2$ is the diagonal map. Since $\pr_1$ and $\pr_2$ agree on $\delta(X)$, their pullbacks of $\Ish_D$ agree modulo $\Ish_{\delta(X)}$, and
\begin{align}\label{YAMUE8e}
 \Ish_Z=\Ish_{\delta(X)}+\pr_1^{-1}\Ish_D\cdot\Osh_{X^2}=\Ish_{\delta(X)}+\pr_2^{-1}\Ish_D\cdot\Osh_{X^2}.
\end{align}
Let $\beta:B=\Bl_Z(X^2)\to X^2$ be the blow-up, and set $s_B=\pr_1\circ\beta$ and $t_B=\pr_2\circ\beta$. Let $\Lsh=\Ish_Z\Osh_B$ be the exceptional ideal, and let $I_s=s_B^{-1}\Ish_D\cdot\Osh_B$ and $I_t=t_B^{-1}\Ish_D\cdot\Osh_B$. By \eqref{YAMUE8e}, both $I_s$ and $I_t$ are contained in $\Lsh$, and
\begin{align}\label{YAMPr5F}
 G_D=\{b\in B:(I_s)_b=\Lsh_b=(I_t)_b\}=B\setminus\bigl(\Supp(\Lsh/I_s)\cup\Supp(\Lsh/I_t)\bigr).
\end{align}
The supports of the coherent sheaves $\Lsh/I_s$ and $\Lsh/I_t$ are closed analytic subsets, so $G_D$ is open in $B$.

Over $X^\circ\times X^\circ$, the ideal $\Ish_Z$ is the unit ideal and $\beta$ is an isomorphism, so $\beta^{-1}(X^\circ\times X^\circ)$ is a copy of $X^\circ\times X^\circ$ contained in $G_D$. Let $U\subset X$ be a coordinate chart $x=(u,v)$ with $\pi|_U=f\pu\wedge\pv$, so that $f$ is a local equation of $D$. On $U^2$, with coordinates $(x,y)$, the ideal of $Z$ is
\begin{align*}
 \Ish_Z|_{U^2}=\bigl(f(x),\,u(y)-u(x),\,v(y)-v(x)\bigr).
\end{align*}

\begin{proposition}\label{YAMsuD7}
The chart of $B|_{U^2}$ on which $f(x)$ generates $\Lsh$ is isomorphic to $W_f$ by
\begin{align}\label{YAMxgmV}
 W_f\longrightarrow B,\qquad (x,\xi)\longmapsto\bigl(x,\,y=x+f(x)J\xi\bigr),\qquad \xi=(a,b).
\end{align}
In this chart, $\Lsh=I_s=(f(x))$ and $I_t=(f(x)A_f)$, and the intersection of this chart with $G_D$ is $H_f$.
\end{proposition}

\begin{proof}
By the description of the blow-up in Section \ref{YAM4QgT}, the chart on which $f(x)$ generates $\Lsh$ is the closure of the graph of
\begin{align*}
 (x,y)\longmapsto\Bigl[1:\frac{u(y)-u(x)}{f(x)}:\frac{v(y)-v(x)}{f(x)}\Bigr]
\end{align*}
over $\{f(x)\ne0\}$, inside $U^2\times\C^2$, where $\C^2$ is the affine chart of $\CP^2$. Writing the affine coordinates as $(-b,a)$, this closure is contained in the incidence locus
\begin{align*}
 \bigl\{(x,y,a,b):u(y)-u(x)=-f(x)b,\ v(y)-v(x)=f(x)a\bigr\}=\{y=x+f(x)J\xi\},
\end{align*}
which is the graph of $t$ over $W_f$, hence a complex manifold isomorphic to $W_f$ by \eqref{YAMxgmV}. The part of this graph over $\{f(x)\ne0\}$ is dense in it, by Lemma \ref{YAMd9TH} applied to the submersion $W_f\to U$, and it is contained in the graph of the map above. The closure is therefore the whole incidence locus, with its reduced structure. In this chart, $\Lsh$ is generated by $f(x)$, and $I_s=(f(x))$. By \eqref{YAMzBms}, $I_t=(f(y))=(f(x)A_f)$. Since $f(x)$ is a non-zero-divisor in the local rings of $W_f$, the equality $(f(x)A_f)=(f(x))$ at a point is equivalent to $A_f$ being a unit there. Hence the chart meets $G_D$ in $\{A_f\ne0\}=H_f$.
\end{proof}

\begin{proposition}\label{YAMg4o6}
The open set $G_D$ is a complex manifold of dimension four, covered by $\beta^{-1}(X^\circ\times X^\circ)$ and by the charts $H_f$ of Proposition \ref{YAMsuD7}. The maps $s=s_B|_{G_D}$ and $t=t_B|_{G_D}$ are surjective submersions, and the exchange of factors of $X^2$ lifts to a biholomorphic involution $\iota$ of $G_D$ with $s\circ\iota=t$.
\end{proposition}

\begin{proof}
Let $g\in G_D$. If $s(g)\notin|D|$, then $(I_s)_g$ is the unit ideal, so $\Lsh_g$ and $(I_t)_g$ are the unit ideal as well. Thus $\beta(g)\notin Z$ and $t(g)\notin|D|$, and $g\in\beta^{-1}(X^\circ\times X^\circ)$. If $s(g)=x\in|D|$, then $\Ish_{\delta(X)}\Osh_{B}\subset\Lsh$ and $\Lsh_g=(I_s)_g$, which is a proper ideal of $\Osh_{B,g}$. Every function vanishing on $\delta(X)$ therefore vanishes at $\beta(g)$, so $t(g)=x$. Choose a chart $U$ around $x$ with $\pi|_U=f\pu\wedge\pv$. Then $\Lsh_g$ is generated by $f(x)$, so $g$ lies in the chart of Proposition \ref{YAMsuD7}. These open sets cover $G_D$, and they are complex manifolds of dimension four. On each of them, $s$ is a submersion: it is a projection on $X^\circ\times X^\circ$ and on $W_f$. It is surjective since the unit map of Proposition \ref{YAMGP39} below is a section of $s$.

The exchange of factors $\sigma$ of $X^2$ preserves $Z$ by \eqref{YAMUE8e}, so it lifts to an involution $\iota$ of $B$ with $s_B\circ\iota=t_B$. It exchanges $I_s$ and $I_t$ and preserves $\Lsh$, hence it preserves $G_D$ by \eqref{YAMPr5F}. Thus $t=s\circ\iota$ is a surjective submersion.
\end{proof}

\subsection{The groupoid structure}\label{YAM2AjC}

\begin{proposition}\label{YAMGP39}
There is a unique holomorphic groupoid structure on $G_D\rightrightarrows X$ with source $s$ and target $t$ that restricts to the pair groupoid over $X^\circ$. Its unit is the lift of the diagonal map, its inversion is $\iota$, and in every chart of Proposition \ref{YAMsuD7} its operations are given by \eqref{YAMQ6c1}.
\end{proposition}

\begin{proof}
The pullback of $\Ish_Z$ by the diagonal map $\delta:X\to X^2$ is $\Ish_D$, by \eqref{YAMUE8e}, and $\Ish_D$ is locally generated by a non-zero-divisor. Lemma \ref{YAMNBEj} gives a lift $\varepsilon:X\to B$ of $\delta$ with $\varepsilon^{-1}\Lsh\cdot\Osh_X=\Ish_D$. Both $s_B\circ\varepsilon$ and $t_B\circ\varepsilon$ are the identity, so the pullbacks of $I_s$ and $I_t$ are also $\Ish_D$. In the chart of Proposition \ref{YAMsuD7}, the unit is $x\mapsto(x,0)$, which lies in $H_f$ since $A_f(x,0)=1$. Hence $\varepsilon$ takes values in $G_D$.

We now construct the multiplication. The space $S=G_D^{(2)}=\{(h,g):s(h)=t(g)\}$ is a complex manifold, since $s$ is a submersion, and the projection $\pr_2:S\to G_D$ is a submersion. Consider the three endpoint maps
\begin{align*}
 e_1=s\circ\pr_2,\qquad e_2=t\circ\pr_2=s\circ\pr_1,\qquad e_3=t\circ\pr_1.
\end{align*}
Since $I_s=\Lsh=I_t$ on $G_D$, the pullbacks of $I_s$ and $I_t$ by $\pr_2$ coincide, and similarly for $\pr_1$. Hence
\begin{align*}
 e_1^{-1}\Ish_D\cdot\Osh_S=e_2^{-1}\Ish_D\cdot\Osh_S=e_3^{-1}\Ish_D\cdot\Osh_S=:\mathcal E.
\end{align*}
The map $e_1$ is a submersion, so $\mathcal E$ is locally generated by the pullback of a local equation of $D$, which is a non-zero-divisor. Let $p_{13}=(e_1,e_3):S\to X^2$. We claim that
\begin{align}\label{YAM6afa}
 \mathcal E\subset p_{13}^{-1}\Ish_Z\cdot\Osh_S\subset\mathcal E.
\end{align}
The first inclusion holds since $\pr_1^{-1}\Ish_D\subset\Ish_Z$ by \eqref{YAMUE8e}. For the second, it suffices by \eqref{YAMUE8e} to show that $p_{13}^{-1}\Ish_{\delta(X)}\cdot\Osh_S\subset\mathcal E$. On $X^3$, with coordinates $(x,y,z)$, the ideal of $\{x=z\}$ is contained in the sum of the ideals of $\{x=y\}$ and $\{y=z\}$. Near the small diagonal, this follows in a chart from $z-x=(z-y)+(y-x)$, and away from it, one of the two latter ideals is the unit ideal. Pulling back by $(e_1,e_2,e_3)$, the ideal of $\{x=y\}$ becomes the pullback by $\pr_2$ of $(s,t)^{-1}\Ish_{\delta(X)}\cdot\Osh_{G_D}$, which is contained in $\Lsh=I_s$ on $G_D$, and its pullback is contained in $\mathcal E$. The same holds for $\{y=z\}$ with $\pr_1$. This proves \eqref{YAM6afa}.

By \eqref{YAM6afa} and Lemma \ref{YAMNBEj}, the map $p_{13}$ has a unique lift $m:S\to B$, with $m^{-1}\Lsh\cdot\Osh_S=\mathcal E$. Since $s_B\circ m=e_1$ and $t_B\circ m=e_3$, we also have $m^{-1}I_s\cdot\Osh_S=m^{-1}I_t\cdot\Osh_S=\mathcal E$. The natural surjection $m^*\Lsh\to\mathcal E$ is a surjection between invertible sheaves, hence an isomorphism, and the images of $m^*I_s$ and $m^*I_t$ in $m^*\Lsh$ generate it. Hence $m^*(\Lsh/I_s)=0$ and $m^*(\Lsh/I_t)=0$. At a point $q\in S$, this says that the fibre of $\Lsh/I_s$ at $m(q)$ vanishes, and Nakayama's lemma gives $(\Lsh/I_s)_{m(q)}=0$. The same holds for $I_t$, so $m$ takes values in $G_D$.

In a chart of Proposition \ref{YAMsuD7} containing $x=e_1(q)$, $y=e_2(q)$ and $z=e_3(q)$, write $g=(x,\xi)$ and $h=(y,\eta)$. Then
\begin{align*}
 z-x=f(x)J\xi+f(y)J\eta=f(x)J\bigl(\xi+A_f(x,\xi)\eta\bigr),
\end{align*}
so $(x,\xi+A_f(x,\xi)\eta)$ is a lift of $p_{13}$, and by uniqueness it is $m(h,g)$. On $\{f(x)\ne0\}$, the inversion $\iota$ of Proposition \ref{YAMg4o6} is given in the chart by $(x,\xi)\mapsto(t(x,\xi),\xi')$ for the unique $\xi'$ with $x=y+f(y)J\xi'$, that is, $\xi'=-\xi/A_f(x,\xi)$, and this formula holds on the whole chart by Lemma \ref{YAMd9TH}.

Over $X^\circ$, these maps are the operations of the pair groupoid. Each space $G_D^{(r)}$ of composable arrows is a complex manifold, obtained by successive fibre products along submersions, and its first source map $G_D^{(r)}\to X$ is a submersion. The two sides of each groupoid axiom are holomorphic maps from some $G_D^{(r)}$ to the Hausdorff space $G_D$, and they agree on the inverse image of $X^\circ$, where the groupoid is the pair groupoid. Lemma \ref{YAMd9TH} proves the axioms. Uniqueness follows in the same way.
\end{proof}

\subsection{The symplectic form}\label{YAMCLI7}

\begin{proposition}\label{YAM1fNY}
The forms $\Omega_f$ of the charts of Proposition \ref{YAMsuD7} and the form $\pr_1^*\omega-\pr_2^*\omega$ on $X^\circ\times X^\circ$ glue to a multiplicative holomorphic symplectic form $\Omega_\pi$ on $G_D$. The source is a Poisson map, the target is anti-Poisson, and the unit manifold is Lagrangian.
\end{proposition}

\begin{proof}
By \eqref{YAMZgCS}, each $\Omega_f$ equals $s^*\omega-t^*\omega$ on the open set $s^{-1}(X^\circ)$ of its chart. On the overlap of two charts, the two forms are holomorphic and agree on the dense open subset where the source lies in $X^\circ$, by Lemma \ref{YAMd9TH} applied to $s$. Hence they agree on the overlap, and the forms glue to a holomorphic form $\Omega_\pi$. It is nondegenerate by \eqref{YAMZgCS}, and closed and Poisson in each chart by Proposition \ref{YAMDGX0}. The difference $m^*\Omega_\pi-\pr_1^*\Omega_\pi-\pr_2^*\Omega_\pi$ is a holomorphic form on $G_D^{(2)}$ that vanishes where the first source lies in $X^\circ$, hence everywhere by Lemma \ref{YAMd9TH}. Finally, $C_f(x,0)=0$, so the restriction of $\Omega_f$ to the units $\{\xi=0\}$ vanishes, and $\varepsilon(X)$ has half the dimension of $G_D$.
\end{proof}

\subsection{Source fibres and coordinate changes}\label{YAM1fNZ}

\begin{proposition}\label{YAMg4o5}
The groupoid $G_D$ is source-connected. If $D$ has a point at which it is smooth and reduced, then $G_D$ is not source-simply-connected.
\end{proposition}

\begin{proof}
If $x\in X^\circ$, the source fibre $s^{-1}(x)$ is $\{x\}\times X^\circ$, by the proof of Proposition \ref{YAMg4o6}. The set $X^\circ$ is the complement of a proper analytic subset of the connected manifold $X$, so it is connected. If $x\in|D|$, the source fibre is the isotropy group of Proposition \ref{YAMTY9G}, which is $\C^2$ or the complement of an affine line in $\C^2$, and is connected. If $D$ is smooth and reduced at $x$, then $\dd f_x\ne0$, and the source fibre is the complement of an affine line in $\C^2$, which is homotopy equivalent to a circle.
\end{proof}

The parameter $\xi$ of Proposition \ref{YAMsuD7} transforms as a covector along $D$. Let $x'=\varphi(x)$ be a change of coordinates, with coefficient $f'$. Then $f'\circ\varphi=(\det D\varphi)f$. Let $Q(x,y)$ be a holomorphic matrix with $\varphi(y)-\varphi(x)=Q(x,y)(y-x)$, for instance $Q=\int_0^1D\varphi_{x+\theta(y-x)}\,\dd\theta$ near the diagonal. Comparing $y'-x'=f'(x')J\xi'$ with $Q(y-x)=f(x)QJ\xi$ gives the transition
\begin{align*}
 \xi'=-(\det D\varphi_x)^{-1}JQ(x,y)J\xi.
\end{align*}
On $D$, we have $x=y$ and $Q=D\varphi_x$. For an invertible $2\times2$ matrix $P$, one has $-JPJ=(\det P)P^{-\mathsf T}$, so the transition on $D$ is $\xi'=D\varphi_x^{-\mathsf T}\xi$, which is the transition of $T^*X$. This agrees with the fact that the isotropy Lie algebra at $x\in|D|$ is $T_x^*X$.

\section{The Hilbert groupoid and algebraicity}\label{YAM2Txx}

In this section, we identify $G_D$ with the Hilbert groupoid $(X,D)^{[1]}$ of Matviichuk, Pym and Schedler, we show that $G_D$ is algebraic when $X$ and $\pi$ are, and we prove Theorems \ref{YAMGP38} and \ref{YAMYKJ1}.

\subsection{The Hilbert groupoid}\label{YAMmphN}
We use the description of $\mathcal H=(X,D)^{[1]}$ given in \cite[Lemma 2.2(5) and Theorem 2.9]{MPS2025}. For $x\in X$, let $M_x=\Ish_x\otimes\Osh_D$, where $\Ish_x$ is the ideal of the point $x$, and let $e_x:M_x\to\Osh_D$ be the map induced by the inclusion $\Ish_x\subset\Osh_X$, called the augmentation. An arrow of $\mathcal H$ from $x$ to $y$ is an isomorphism $M_x\to M_y$ of $\Osh_D$-modules compatible with the augmentations, and a family of arrows over a complex manifold $T$ is an isomorphism of the corresponding flat families of modules over $T\times D$. The source of $\mathcal H$ is a submersion, and its symplectic form $\Omega_{\mathcal H}$ is given in \cite[Theorem 3.3 and Remark 3.4]{MPS2025}. Over $X^\circ$, the augmentations are isomorphisms, $\mathcal H$ is the pair groupoid, and $\Omega_{\mathcal H}$ is the form of the pair groupoid \cite[Remark 3.4]{MPS2025}. Matviichuk, Pym and Schedler work with algebraic surfaces and indicate that the same arguments apply in the complex analytic category \cite[\S3.2]{MPS2025}. We use this analytic version.

\begin{proposition}\label{YAMcWI9}
There is an isomorphism of holomorphic symplectic groupoids $\Psi:G_D\to\mathcal H$ covering the identity of $X$.
\end{proposition}

\begin{proof}
On $\beta^{-1}(X^\circ\times X^\circ)$, an arrow $g$ from $x$ to $y$ has augmentations $e_x$ and $e_y$ that are isomorphisms, and we set $\Psi(g)=e_y^{-1}e_x$. We construct $\Psi$ near an arrow $g_0$ with source in $|D|$ as the classifying map of an isomorphism of flat families.

Choose a neighbourhood $S$ of $g_0$ in $G_D$ and a convex chart $W\subset X$ containing the endpoints $x=s(g)$ and $y=t(g)$ of all $g\in S$, with coordinates $z$ and local equation $f$ of $D$. On $S$, we have $y=x+f(x)w$ with $w=J\xi$. Let $\Gamma_s,\Gamma_t\subset S\times W$ be the graphs of $s$ and $t$, and let $q_x(z)=z-x$ and $q_y(z)=z-y$ be the column vectors of their defining functions. The ideal of $\Gamma_s$ has the Koszul resolution
\begin{align*}
 0\longrightarrow\Osh_{S\times W}\xrightarrow{\ Jq_x\ }\Osh_{S\times W}^2\xrightarrow{\ q_x^{\mathsf T}\ }\Ish_{\Gamma_s}\longrightarrow0,
\end{align*}
and similarly for $\Gamma_t$. The function $f(z)$ is a non-zero-divisor on $\Ish_{\Gamma_s}\subset\Osh_{S\times W}$, so
\begin{align*}
 \Tor_1^{\Osh_{S\times W}}(\Ish_{\Gamma_s},\Osh_{S\times D})=\ker\bigl(f(z):\Ish_{\Gamma_s}\to\Ish_{\Gamma_s}\bigr)=0,
\end{align*}
and the resolution remains exact after tensoring with $\Osh_{S\times D}$. Let $\mathcal M_s=\Ish_{\Gamma_s}\otimes\Osh_{S\times D}$ and $\mathcal M_t=\Ish_{\Gamma_t}\otimes\Osh_{S\times D}$. Their fibres over $g\in S$ are $M_{s(g)}$ and $M_{t(g)}$.

We show that $\mathcal M_s$ is flat over $S$. Let $(q,z)\in S\times D$, and let $A=\Osh_{S,q}$, $R=\Osh_{S\times W,(q,z)}$, $\bar R=R/(f(z))$ and $k=A/\mathfrak m_A$. These are Noetherian local rings, and $R$ is flat over $A$ since the projection $S\times W\to S$ is a submersion. The exact sequence $0\to R\xrightarrow{f(z)}R\to\bar R\to0$ gives $\Tor_1^A(k,\bar R)=\ker\bigl(f(z):R\otimes_Ak\to R\otimes_Ak\bigr)$, and $R\otimes_Ak=\Osh_{W,z}$, on which multiplication by $f$ is injective. By the local criterion for flatness \cite[Tag 00MK]{Stacks}, $\bar R$ is flat over $A$. Let $M$ be the stalk of $\mathcal M_s$ at $(q,z)$. It has the presentation $0\to\bar R\xrightarrow{Jq_x}\bar R^2\to M\to0$. Its fibre over $q$ is the map $\Osh_{D,z}\to\Osh_{D,z}^2$ given by $Jq_x$ with $x=x(q)$. If $z\ne x(q)$, one coordinate of $q_x$ is a unit and this map is injective. If $z=x(q)$, the ring $\Osh_{D,z}=\Osh_{W,z}/(f)$ is a one-dimensional Cohen--Macaulay ring, so its maximal ideal, which is generated by the two coordinates of $q_x$, contains a non-zero-divisor. If both coordinates annihilate $h$, this non-zero-divisor annihilates $h$, so $h=0$. Since $\bar R$ is flat over $A$, we obtain
\begin{align*}
 \Tor_1^A(k,M)=\ker\bigl(\bar R\otimes_Ak\xrightarrow{\ Jq_x\ }(\bar R\otimes_Ak)^2\bigr)=0.
\end{align*}
The module $M$ is finite over the Noetherian local $A$-algebra $\bar R$, so the same criterion shows that $M$ is flat over $A$. The same argument applies to $\mathcal M_t$.

We now compare the two families. The column vector $h(x,z)=\int_0^1\nabla f(x+\theta(z-x))\,\dd\theta$ satisfies $f(z)-f(x)=h(x,z)^{\mathsf T}q_x$. On $S\times D$, we have $f(z)=0$, and since $f(x)w=y-x$,
\begin{align*}
 q_y=q_x-f(x)w=q_x+\bigl(f(z)-f(x)\bigr)w=Kq_x,\qquad K=I+w\,h(x,z)^{\mathsf T}.
\end{align*}
For every $2\times2$ matrix $K$, one has $K^{\mathsf T}JK=(\det K)J$, hence
\begin{align*}
 q_x^{\mathsf T}K^{\mathsf T}=q_y^{\mathsf T},\qquad K^{\mathsf T}Jq_y=(\det K)\,Jq_x.
\end{align*}
The maps $\det K$ in degree $-1$ and $K^{\mathsf T}$ in degree $0$ therefore form a morphism from the resolution of $\mathcal M_t$ to that of $\mathcal M_s$, and they induce a morphism $\alpha:\mathcal M_t\to\mathcal M_s$ compatible with the maps to $\Osh_{S\times D}$, which are the augmentations. On the graphs in $S\times D$, we have $x=y=z$ and
\begin{align*}
 \det K=1+h(x,x)^{\mathsf T}w=1+\dd f_x(J\xi)=A_f(x,\xi)\ne0.
\end{align*}
Both maps between free modules are therefore invertible on a neighbourhood of the graphs, and $\alpha$ is an isomorphism there. Away from the graphs, the two augmentations are isomorphisms, and the compatibility forces $\alpha=e_s^{-1}e_t$. This also defines $\alpha$ outside $S\times W$, and these local isomorphisms glue to an isomorphism $\alpha:\mathcal M_t\to\mathcal M_s$ over $S\times D$, compatible with the augmentations. Its inverse is an isomorphism of flat families, and it defines a holomorphic map $\Psi_S:S\to\mathcal H$ covering $(s,t)$. On $S\cap\beta^{-1}(X^\circ\times X^\circ)$, it agrees with $e_y^{-1}e_x$. The maps $\Psi_S$ and the map on $\beta^{-1}(X^\circ\times X^\circ)$ agree on overlaps by Lemma \ref{YAMd9TH}, since they agree where the source lies in $X^\circ$, so they glue to a holomorphic map $\Psi$ that covers the identity of $X$. The same argument on $G_D^{(2)}$ shows that $\Psi$ preserves the multiplication.

We show that $\Psi$ is bijective on each source fibre. Over $X^\circ$, both groupoids are the pair groupoid and $\Psi$ is the identity. Fix $p\in|D|$, and let $R=\Osh_{X,p}$, $\mathfrak m=\mathfrak m_p$ and $f$ a generator of $\Ish_{D,p}$. Then $M_p=\mathfrak m/f\mathfrak m$, and the kernel of $e_p:M_p\to R/(f)$ is $(f)/f\mathfrak m=\C e_f$, where $e_f$ is the class of $f$. Every arrow of $\mathcal H$ from $p$ ends at $p$, since it preserves the cokernel $\C_p$ of the augmentation, and as the source fibre is reduced, its target map is constant as a morphism. An endomorphism $\alpha$ of $M_p$ compatible with $e_p$ satisfies $e_p\circ(\alpha-\id)=0$, so $\alpha-\id$ takes values in $\C e_f$ and factors through $M_p/\mathfrak mM_p=\mathfrak m/\mathfrak m^2$. Hence
\begin{align*}
 \alpha=\alpha_w=\id+e_f\,\varphi_w,\qquad \varphi_w\in\Hom_\C(\mathfrak m/\mathfrak m^2,\C)=T_pX,
\end{align*}
for a unique $w\in T_pX$. Since $\varphi_w(e_f)=\dd f_p(w)$, the endomorphism $\alpha_w$ is invertible exactly when $1+\dd f_p(w)\ne0$, with inverse $\id-e_f\varphi_w/(1+\dd f_p(w))$. These formulas hold in families: over a complex manifold $T$, a morphism of $\Osh_T\boxtimes M_p$ compatible with the augmentation is determined by the images of the two generators of $\mathfrak m/\mathfrak m^2$, which are holomorphic functions on $T$. The source fibre of $\mathcal H$ over $p$ is therefore identified holomorphically with $\{w:1+\dd f_p(w)\ne0\}$.

At $x=y=p$, the presentation map $q_p^{\mathsf T}$ sends the class of $h(p,z)$ to $e_f$, since $q_p^{\mathsf T}h(p,z)=f(z)$. Hence $K^{\mathsf T}-I=h\,w^{\mathsf T}$ acts on $M_p$ as $e_f\varphi_w$, and $\alpha=\alpha_w$ with $w=J\xi$. Its inverse is $\alpha_{w'}$ with $w'=-w/(1+\dd f_p(w))$. The restriction of $\Psi$ to the source fibre over $p$ is therefore
\begin{align*}
 \xi\longmapsto-\frac{J\xi}{1+\dd f_p(J\xi)}.
\end{align*}
The map $c(w)=-w/(1+\lambda(w))$, with $\lambda$ linear, satisfies $1+\lambda(c(w))=(1+\lambda(w))^{-1}$ and $c(c(w))=w$, so it is a biholomorphic involution of $\{1+\lambda\ne0\}$. Hence $\Psi$ restricts to a biholomorphism on every source fibre, and it is bijective.

The exact sequences $0\to\ker\dd s\to TG\to s^*TX\to0$ for both groupoids, together with the fact that $\Psi$ covers the identity of $X$ and is a biholomorphism on source fibres, show that $\dd\Psi$ is invertible everywhere. A bijective local biholomorphism is a biholomorphism. Finally, $\Psi^*\Omega_{\mathcal H}$ and $\Omega_\pi$ agree on $\beta^{-1}(X^\circ\times X^\circ)$, where both are the form of the pair groupoid, and hence on $G_D$ by Lemma \ref{YAMd9TH}.
\end{proof}

\subsection{Algebraicity}\label{YAMrQWO}

\begin{proposition}\label{YAMwjau}
Let $X$ be a smooth connected algebraic surface over $\C$ and let $\pi\ne0$ be an algebraic Poisson structure on $X$. The open subset $G_D^{\mathrm{alg}}$ of the algebraic blow-up $\Bl_Z(X^2)$ defined by \eqref{YAMPr5F} carries a smooth algebraic symplectic groupoid structure whose analytification is $(G_D,\Omega_\pi)$. It is quasi-projective if $X$ is.
\end{proposition}

\begin{proof}
The open subscheme $G_D^{\mathrm{alg}}$ is separated and of finite type. Near a point of $D$, choose \'etale coordinates $\chi=(u,v):U\to\mathbb A^2$ on an affine open $U\subset X$ and write $\pi=f\pu\wedge\pv$. Since $\chi$ is \'etale, the diagonal is open and closed in $U\times_{\mathbb A^2}U$. Let $N\subset U^2$ be the complement of the other components of this fibre product. On $N$, the ideal of the diagonal is $(\delta u,\delta v)$, where $\delta u=u(y)-u(x)$ and $\delta v=v(y)-v(x)$. Let
\begin{align}\label{YAMQLKX}
 C=\bigl\{(x,y,a,b)\in N\times\mathbb A^2:\delta u=-f(x)b,\ \delta v=f(x)a\bigr\}.
\end{align}
It is an open subscheme of the base change of $\chi$ by $(x,a,b)\mapsto\chi(x)+f(x)J(a,b)$, hence \'etale over $U\times\mathbb A^2$ and smooth. Its projection to $x$ is smooth, hence open, so $\{f(x)\ne0\}$ meets every irreducible component of $C$. Over an affine open $\Spec R\subset N$, the coordinate ring $P=R[a,b]/(\delta u+fb,\delta v-fa)$ of $C$ is reduced, and $f$ lies in no minimal prime. Hence $P\to P[1/f]=R[1/f]$ is injective, and its image is $R[\delta u/f,\delta v/f]$, which is the affine chart of the Rees algebra of $J=(f,\delta u,\delta v)$ at the generator $f$ \cite[Tag 0804]{Stacks}. Thus \eqref{YAMQLKX} is the chart of the blow-up on which $f(x)$ generates $\Lsh$.

Since $\chi$ is \'etale, the conormal isomorphism of the diagonal gives
\begin{align*}
 f(y)-f(x)-f_u(x)\,\delta u-f_v(x)\,\delta v\in(\delta u,\delta v)^2.
\end{align*}
On $C$, the pullback of $(\delta u,\delta v)^2$ lies in $(f(x)^2)$, and $f(x)$ is a non-zero-divisor. The left-hand side therefore has a unique regular quotient $C_f$ by $f(x)^2$, and these local quotients glue by uniqueness. Then $f(y)=f(x)A_f$ with $A_f=1-bf_u+af_v+fC_f$, so the intersection of this chart with $G_D^{\mathrm{alg}}$ is $C\cap\{A_f\ne0\}$, on which the source is smooth. The inversion is the lift of the exchange of factors, so the target is smooth, and the unit section gives surjectivity. Together with the inverse image of $X^\circ\times X^\circ$, these charts cover $G_D^{\mathrm{alg}}$.

The unit and the multiplication lift algebraically. The inclusions \eqref{YAM6afa} are equalities of algebraic ideals, the common ideal is invertible because the first source map is smooth, hence flat, and $D$ is a Cartier divisor, and the universal property of the blow-up \cite[Tag 0806]{Stacks} gives regular lifts. The arguments with invertible sheaves and Nakayama's lemma in the proof of Proposition \ref{YAMGP39} put their images in $G_D^{\mathrm{alg}}$. The spaces of composable arrows are smooth, and their first source maps are smooth. The inverse images of $X^\circ$ are therefore dense in every component, and schematically dense since these spaces are reduced. The groupoid axioms hold there and extend by separatedness.

Formula \eqref{YAMsuD6} in the \'etale coframe $(\dd u,\dd v,\dd a,\dd b)$ defines a regular $2$-form with invertible Pfaffian $-A_f^{-1}$, since the computation in the proof of Proposition \ref{YAMDGX0} uses only \eqref{YAMQLKX} and \eqref{YAMzBms}. The forms glue on overlaps by schematic density. Closedness, the Poisson conditions and multiplicativity are equalities of sections of locally free sheaves that hold on dense open subsets, hence everywhere.

It remains to compare with the analytic construction. For every point of $X^2$, the analytic local ring is flat over the algebraic local ring \cite[\S2, Proposition 3]{Serre1956}. Hence, for the ideal $J$ of $Z$ in an affine open $\Spec R$, we have $J^n\otimes_RR^{\mathrm{an}}=(JR^{\mathrm{an}})^n$ for every $n$, and the Rees algebra of $J$ commutes with this base change. On each affine chart of the blow-up, the analytification of $R[J/f]$ is therefore the corresponding chart of the analytic blow-up, and the algebraic blow-up analytifies to the analytic one. The coherent quotients $\Lsh/I_s$ and $\Lsh/I_t$ analytify to their analytic counterparts, so the open subsets agree. The structure maps agree by the uniqueness of lifts, and the forms agree since they agree on the pair groupoid. Finally, a blow-up is projective over $X^2$, so $G_D^{\mathrm{alg}}$ is quasi-projective if $X$ is.
\end{proof}

\subsection{Proofs of Theorems \ref{YAMGP38} and \ref{YAMYKJ1}}\label{YAMQLKY}

\begin{proof}[\upshape\bfseries Proof of Theorem \ref{YAMGP38}]
By \eqref{YAMPr5F} and Proposition \ref{YAMg4o6}, $G_D$ is open in $B$ and is a complex manifold of dimension four, on which $s$ and $t$ are surjective submersions. By Propositions \ref{YAMGP39} and \ref{YAM1fNY}, it is a holomorphic symplectic groupoid integrating $(X,\pi)$ that restricts to the pair groupoid over $X^\circ$. It is isomorphic to $(X,D)^{[1]}$ by Proposition \ref{YAMcWI9}, and it is algebraic when $X$ and $\pi$ are by Proposition \ref{YAMwjau}.
\end{proof}

\begin{proof}[\upshape\bfseries Proof of Theorem \ref{YAMYKJ1}]
Let $g\in G_D$ with $s(g),t(g)\in U$. If $s(g)\in|D|$, then $g$ lies in the chart of Proposition \ref{YAMsuD7} by the proof of Proposition \ref{YAMg4o6}. Otherwise $f(s(g))\ne0$ is a unit, so $f(x)$ generates $\Lsh$ at $g$ and $g$ again lies in this chart. By Proposition \ref{YAMsuD7}, the open set $s^{-1}(U)\cap t^{-1}(U)$ is therefore isomorphic to $H_f$. By Propositions \ref{YAMGP39} and \ref{YAM1fNY}, its structure maps and symplectic form are those of Proposition \ref{YAMDGX0}. The isotropy groups are computed in Proposition \ref{YAMTY9G}.
\end{proof}

If $D=\varnothing$, the construction gives the pair groupoid of the symplectic surface $X$. For $\pi=0$, the subspace $D=X$ is not a Cartier divisor, and the additive groupoid $T^*X$ plays the role of $G_D$.

\section{The rational cotangent model on the projective plane}\label{YAMDBfz}

In this section, we construct the rational model of Theorem \ref{YAMhs0g}(1). We first write the displacement along the anchor in homogeneous coordinates, then compute the factors $\Delta$ and $\Lambda$ that control the domain, and finally lift the rational target to the blow-up groupoid $G_D$.

Let $X=\CP^2$. Taking determinants in the Euler sequence gives $\bigwedge^2TX\simeq\Osh_X(3)$. We fix a volume form on $\C^3$ and represent $\pi_F$ by a homogeneous cubic $F$. Unless stated otherwise, we assume $F\ne0$ and give $D=\{F=0\}$ its divisor structure.

\subsection{Charts and directional polynomials}\label{YAMSU8i}
To fix the signs, we use the standard charts
\begin{align}\label{YAMIoEL}
\begin{array}{c|c|c}
 \text{open set}&(u_i,v_i)&f_i(u_i,v_i)\\\hline
 U_0=\{z_0\ne0\}&(z_1/z_0,\,z_2/z_0)&F(1,u_0,v_0)\\
 U_1=\{z_1\ne0\}&(z_0/z_1,\,z_2/z_1)&-F(u_1,1,v_1)\\
 U_2=\{z_2\ne0\}&(z_1/z_2,\,z_0/z_2)&-F(v_2,u_2,1)
\end{array}
\end{align}
in which $\pi_F=f_i\frac{\partial}{\partial u_i}\wedge\frac{\partial}{\partial v_i}$. These signs are checked in Proposition \ref{YAMpaNf}. More generally, for an invertible matrix $P$, the frame $z'=Pz$ gives an affine chart $\{z'_0\ne0\}$ with coefficient obtained from $F'=(\det P)\,F\circ P^{-1}$. We call these charts projective affine charts.

In a projective affine chart with coefficient $f$ and fibre coordinates $p=(p_u,p_v)$, let $\partial_p=-p_v\pu+p_u\pv$, with $p$ held constant, and set
\begin{align*}
 \rho_x(p)&=-\frac13\,\partial_pf(x)=\frac{f_up_v-f_vp_u}{3},\qquad r_x(p)=1+\rho_x(p),\\
 \mu_x(p)&=\partial_p^2f(x)=p_v^2f_{uu}-2p_up_vf_{uv}+p_u^2f_{vv},\\
 \nu_x(p)&=\partial_p^3f(x)=-p_v^3f_{uuu}+3p_up_v^2f_{uuv}-3p_u^2p_vf_{uvv}+p_u^3f_{vvv}.
\end{align*}
They are homogeneous of degrees $1$, $2$ and $3$ in $p$. When the point and the covector are clear, we write $\rho$, $r$, $\mu$ and $\nu$.

\subsection{The homogeneous displacement}\label{YAMAQk7}
The holomorphic cotangent bundle has the presentation
\begin{align*}
 T^*\CP^2=\mathcal N/\C^*,\qquad \mathcal N=\{(z,\zeta)\in(\C^3\setminus\{0\})\times(\C^3)^*:\zeta(z)=0\},\qquad c\cdot(z,\zeta)=(cz,c^{-1}\zeta).
\end{align*}
The form $\zeta\,\dd z$ on $\mathcal N$ descends to the tautological form. In the chart $U_0$, the normalized representative of $(x,p)$ is
\begin{align}\label{YAMLtGA}
 z=(1,u,v),\qquad \zeta=(-up_u-vp_v,\,p_u,\,p_v).
\end{align}
Cross products are computed in the fixed homogeneous coordinates. Under $z'=Pz$, we replace $F$ by $F'=(\det P)\,F\circ P^{-1}$ and $\zeta$ by $P^{-\mathsf T}\zeta$. The identity
\begin{align*}
 (P^{-\mathsf T}a)\times(P^{-\mathsf T}b)=(\det P)^{-1}P(a\times b)
\end{align*}
makes the following constructions compatible with every projective frame.

The Poisson structure lifts to $\C^3\setminus\{0\}$ as
\begin{align*}
 \widetilde\pi_F=\frac13\Bigl(F_{z_0}\frac{\partial}{\partial z_1}\wedge\frac{\partial}{\partial z_2}+F_{z_1}\frac{\partial}{\partial z_2}\wedge\frac{\partial}{\partial z_0}+F_{z_2}\frac{\partial}{\partial z_0}\wedge\frac{\partial}{\partial z_1}\Bigr).
\end{align*}
Its coefficient vector is $\frac13\nabla F$. In dimension three, the Jacobi identity for such a bivector reads $\nabla F\cdot\operatorname{curl}(\nabla F)=0$, which holds. The coefficients are homogeneous of degree two, so $\widetilde\pi_F$ is invariant under dilations and projects to $\CP^2$. In the chart $z_0=1$, Euler's identity gives
\begin{align*}
 \widetilde\pi_F\Bigl(\dd\frac{z_1}{z_0},\dd\frac{z_2}{z_0}\Bigr)=\frac{F_{z_0}+uF_{z_1}+vF_{z_2}}{3}=F(1,u,v),
\end{align*}
so the projected bivector is $\pi_F$, and this fixes the factor $\frac13$. The anchor of $\widetilde\pi_F$ applied to $\zeta$ is
\begin{align*}
 \widetilde\pi_F^\sharp(\zeta)=\tfrac13\,\dd F_z\times\zeta.
\end{align*}

\begin{proposition}\label{YAMpaNf}
The vector field
\begin{align}\label{YAMZmya}
 \dot z=\tfrac13\,\dd F_z\times\zeta,\qquad \dot\zeta=0
\end{align}
on $\mathcal N$ descends to a holomorphic Poisson spray $V_F$ on $T^*\CP^2$. In a projective affine chart with coefficient $f$, it is
\begin{align}\label{YAM9gy4}
 V_f=f(x)Jp\cdot\frac{\partial}{\partial x}+\rho_x(p)\,p\cdot\frac{\partial}{\partial p}.
\end{align}
The formula
\begin{align*}
 Z_F(z,\zeta)=z+\tfrac13\,\dd F_z\times\zeta,\qquad T_F([z,\zeta])=[Z_F(z,\zeta)]
\end{align*}
defines a holomorphic map on the open set where $Z_F\ne0$. When the base point and its image lie in a projective affine chart with coefficient $f$, it is given by
\begin{align}\label{YAMPw7X}
 T_F(x,p)=\Bigl(u-\frac{f(x)p_v}{r_x(p)},\ v+\frac{f(x)p_u}{r_x(p)}\Bigr).
\end{align}
The signs of \eqref{YAMIoEL} are those of $\pi_F$.
\end{proposition}

\begin{proof}
The vector field is tangent to $\mathcal N$, since
\begin{align*}
 \frac{\dd}{\dd t}\zeta(z)=\tfrac13\,\zeta(\dd F_z\times\zeta)=0.
\end{align*}
Since $\dd F_{cz}=c^2\dd F_z$,
\begin{align*}
 \tfrac13\,\dd F_{cz}\times(c^{-1}\zeta)=c\cdot\tfrac13\,\dd F_z\times\zeta,\qquad Z_F(cz,c^{-1}\zeta)=c\,Z_F(z,\zeta),
\end{align*}
so the vector field and the map $Z_F$ are equivariant, and they descend to $T^*\CP^2$.

In the representative \eqref{YAMLtGA}, Euler's identity gives $F_{z_0}=3f-uf_u-vf_v$, with $f=f_0$, while $F_{z_1}=f_u$ and $F_{z_2}=f_v$. A direct computation gives
\begin{align*}
 \tfrac13\,\dd F_z\times\zeta=\bigl(\rho,\ u\rho-fp_v,\ v\rho+fp_u\bigr).
\end{align*}
For instance, the first component is $\frac13(F_{z_1}p_v-F_{z_2}p_u)=\rho$, and the second is
\begin{align*}
 \tfrac13\bigl(F_{z_2}(-up_u-vp_v)-F_{z_0}p_v\bigr)=\tfrac13\bigl(u(f_up_v-f_vp_u)-3fp_v\bigr)=u\rho-fp_v.
\end{align*}
Before normalization, $u=z_1/z_0$, $v=z_2/z_0$, $p_u=z_0\zeta_1$ and $p_v=z_0\zeta_2$. Along the flow of \eqref{YAMZmya} at $z_0=1$, we get
\begin{align*}
 \dot u=\dot z_1-u\dot z_0=-fp_v,\qquad \dot v=\dot z_2-v\dot z_0=fp_u,\qquad \dot p_u=\dot z_0\,\zeta_1=\rho p_u,\qquad \dot p_v=\rho p_v,
\end{align*}
which is \eqref{YAM9gy4}. Its horizontal part is the anchor \eqref{YAM4Fz6}, and its vertical part is quadratic in $p$, so \eqref{YAM4hOS} holds. At $z_0=1$, the first component of $Z_F$ is $r=1+\rho$, and dividing $Z_F=(r,ur-fp_v,vr+fp_u)$ by it gives \eqref{YAMPw7X} in $U_0$. For a frame $P$, apply the same computation to $z'=Pz$, $\zeta'=P^{-\mathsf T}\zeta$ and $F'=(\det P)F\circ P^{-1}$. The identity for cross products gives $Z_{F'}(z',\zeta')=PZ_F(z,\zeta)$ and transforms the vector field accordingly, so the formulas hold in every projective affine chart. For the signs of \eqref{YAMIoEL}, write $\widetilde\pi_F(\dd z_j,\dd z_k)=\frac13F_{z_i}$ for $(i,j,k)$ a cyclic permutation of $(0,1,2)$. In $U_1$, at $z_1=1$ with $u_1=z_0$ and $v_1=z_2$,
\begin{align*}
 \widetilde\pi_F(\dd z_0-u_1\dd z_1,\dd z_2-v_1\dd z_1)=-\tfrac13\bigl(F_{z_1}+u_1F_{z_0}+v_1F_{z_2}\bigr)=-F(u_1,1,v_1),
\end{align*}
and the computation in $U_2$ is the same.
\end{proof}

\subsection{The domain factors}\label{YAMEuRt}
Let $f$ be the coefficient of a projective affine chart, which is a polynomial of degree at most three. By \eqref{YAMjP4M}, the restriction of $A_f$ to the line through a covector is
\begin{align}\label{YAMCu6h}
 a_{x,p}(k)=A_f(x,kp)=1-3\rho k+\frac f2\,\mu k^2+\frac{f^2}6\,\nu k^3,
\end{align}
where $f$, $\rho$, $\mu$ and $\nu$ are evaluated at $(x,p)$. Differentiating \eqref{YAMzBms} in $k$ and using the polynomial identity, we obtain, without division by $f$,
\begin{align}\label{YAMF8DK}
 f(x+f(x)kJp)=f(x)\,a_{x,p}(k),\qquad a_{x,p}'(k)=(\partial_pf)(x+f(x)kJp).
\end{align}
We define
\begin{align}
 \Delta_f&=r^2(1-2\rho)+\frac{fr}{2}\,\mu+\frac{f^2}{6}\,\nu,\label{YAMNZkj}\\
 \Lambda_f&=1-\rho^2+\frac f6\,\mu.\notag
\end{align}

\begin{lemma}\label{YAMNvDM}
Let $r\ne0$ and $y=x+(f(x)/r)Jp$. Then
\begin{align}\label{YAMoRTe}
 A_f(x,p/r)=\frac{\Delta_f}{r^3},\qquad \rho_y(p)=\rho-\frac{f\mu}{3r}-\frac{f^2\nu}{6r^2}.
\end{align}
Moreover,
\begin{align}\label{YAMJzcm}
 r\,A_f(x,p/r)+\rho_y(p)=\frac{\Lambda_f}{r},\qquad 1-\rho_y\Bigl(-\frac{p}{rA_f(x,p/r)}\Bigr)=\frac{\Lambda_f}{r^2A_f(x,p/r)}
\end{align}
when $A_f(x,p/r)\ne0$. The fibrewise homogeneous components of $\Delta_f$ of degrees one and two are $0$ and $3(\Lambda_f-1)$.
\end{lemma}

\begin{proof}
Evaluating \eqref{YAMCu6h} at $k=1/r$ and multiplying by $r^3$ gives
\begin{align*}
 r^3a_{x,p}(1/r)=r^3-3\rho r^2+\frac{fr}{2}\mu+\frac{f^2}{6}\nu=r^2(1-2\rho)+\frac{fr}{2}\mu+\frac{f^2}{6}\nu,
\end{align*}
since $r-3\rho=1-2\rho$. By \eqref{YAMF8DK}, $\rho_y(p)=-\frac13a'_{x,p}(1/r)$, and $a'_{x,p}(k)=-3\rho+f\mu k+\frac{f^2}{2}\nu k^2$ gives the second identity of \eqref{YAMoRTe}. In $rA_f(x,p/r)+\rho_y(p)=\Delta_f/r^2+\rho_y(p)$, the terms involving $\nu$ cancel, and
\begin{align*}
 \frac{\Delta_f}{r^2}+\rho_y(p)=1-2\rho+\frac{f\mu}{2r}+\rho-\frac{f\mu}{3r}=1-\rho+\frac{f\mu}{6r}=\frac{(1-\rho)(1+\rho)}{r}+\frac{f\mu}{6r}=\frac{\Lambda_f}{r}.
\end{align*}
The second identity of \eqref{YAMJzcm} follows from the first, since $\rho_y$ is linear. Finally, $r^2(1-2\rho)=1-3\rho^2-2\rho^3$, so
\begin{align*}
 \Delta_f=1-3\rho^2+\frac{f\mu}{2}+\Bigl(-2\rho^3+\frac{f\rho\mu}{2}+\frac{f^2\nu}{6}\Bigr),
\end{align*}
whose components of degrees one, two and three are $0$, $-3\rho^2+\frac{f\mu}2=3(\Lambda_f-1)$ and the bracket.
\end{proof}

\subsection{The cotangent model in a chart}\label{YAMJzcn}
The change from cotangent coordinates to the parameter of Theorem \ref{YAMYKJ1} is
\begin{align}\label{YAMP6lc}
 \psi(x,p)=\Bigl(x,\frac{p}{r_x(p)}\Bigr),\qquad \psi^{-1}(x,\xi)=\Bigl(x,\frac{\xi}{1-\rho_x(\xi)}\Bigr).
\end{align}
Since $\rho_x$ is linear,
\begin{align*}
 1-\rho_x\Bigl(\frac{p}{1+\rho_x(p)}\Bigr)=\frac{1}{1+\rho_x(p)},
\end{align*}
so $\psi$ is a biholomorphism from $\{r_x(p)\ne0\}$ onto $\{1-\rho_x(\xi)\ne0\}$. It fixes the zero section and has identity differential there. Its fibre Jacobian is
\begin{align}\label{YAMPI71}
 D_p\psi=r^{-1}I-r^{-2}\,p\otimes\rho_x,\qquad \det D\psi=r^{-2}\bigl(1-\rho_x(p)/r\bigr)=r^{-3}.
\end{align}
To retain the inversion, we set
\begin{align}\label{YAMdC3W}
 E_f=\{(x,\xi)\in H_f:1-\rho_x(\xi)\ne0,\ 1-\rho_{t(x,\xi)}(-\xi/A_f(x,\xi))\ne0\}.
\end{align}
The first condition says that $(x,\xi)$ lies in the image of $\psi$, and the second that its inverse does. Thus $E_f$ is open, invariant under the inversion of $H_f$, and contains the units.

\begin{theorem}\label{YAMCa05}
Let $O_f=\psi^{-1}(E_f)$. Then
\begin{align}\label{YAMPmET}
 O_f=\bigl\{(x,p)\in T^*U:T_F(x,p)\in U,\ r_x(p)\Delta_f(x,p)\Lambda_f(x,p)\ne0\bigr\},
\end{align}
and $\psi:O_f\to E_f$ is a biholomorphism. The local groupoid on $O_f$ obtained by transport from the local restriction of $H_f$ to $E_f$ has source $\tau$, unit $x\mapsto(x,0)$, target $T_F$ given by \eqref{YAMPw7X}, inversion
\begin{align}\label{YAMR4bi}
 \iota(x,p)=\Bigl(T_F(x,p),-\frac{r_x(p)}{\Lambda_f(x,p)}\,p\Bigr),
\end{align}
and multiplication
\begin{align}\label{YAMPHnY}
 (y,\eta)\cdot(x,p)=\Bigl(x,\frac{r^2r_y\,p+\Delta_f(x,p)\,\eta}{r^2r_y-\Delta_f(x,p)\,\rho_x(\eta)}\Bigr),\qquad r=r_x(p),\quad r_y=r_y(\eta),
\end{align}
defined on the composable pairs for which the denominator is nonzero and the product lies in $O_f$. Its symplectic form $\Omega^\dir_f=\psi^*\Omega_f$ satisfies
\begin{align}\label{YAM4H59}
 \Pf[\Omega_f^\dir]=-\Delta_f^{-1},\qquad \det[\Omega_f^\dir]=\Delta_f^{-2}.
\end{align}
\end{theorem}

\begin{proof}
Let $(x,p)$ with $r=r_x(p)\ne0$, and let $\xi=p/r$. Then $t(x,\xi)=T_F(x,p)$ by \eqref{YAMPw7X}, and $A_f(x,\xi)=\Delta_f/r^3$ by \eqref{YAMoRTe}. The condition $1-\rho_x(\xi)\ne0$ is automatic. By \eqref{YAMJzcm}, the last condition in \eqref{YAMdC3W} is $\Lambda_f\ne0$. This proves \eqref{YAMPmET}. The inverse of $(x,\xi)$ in $H_f$ is $(y,-p/(rA))$ with $y=T_F(x,p)$ and $A=A_f(x,\xi)$, and by \eqref{YAMP6lc} and \eqref{YAMJzcm} its cotangent coordinate is
\begin{align*}
 -\frac{p}{rA}\cdot\frac{1}{1-\rho_y(-p/(rA))}=-\frac{p}{rA+\rho_y(p)}=-\frac{rp}{\Lambda_f},
\end{align*}
which is \eqref{YAMR4bi}. For the product, the parameter of $(y,\eta)$ is $\eta/r_y$, so the product in $H_f$ has parameter
\begin{align*}
 \xi''=\frac pr+\frac{\Delta_f}{r^3}\cdot\frac{\eta}{r_y}=\frac{r^2r_yp+\Delta_f\eta}{r^3r_y}.
\end{align*}
Since $1-\rho_x(p/r)=1/r$, we have $1-\rho_x(\xi'')=(r^2r_y-\Delta_f\rho_x(\eta))/(r^3r_y)$, and \eqref{YAMP6lc} gives \eqref{YAMPHnY}. The form is transported from $E_f$, so it is symplectic and multiplicative. Its Pfaffian is the product of $\Pf[\Omega_f]=-A_f^{-1}$, evaluated at $\psi(x,p)$, and the Jacobian determinant $r^{-3}$ of \eqref{YAMPI71}, which is $-r^3\Delta_f^{-1}r^{-3}=-\Delta_f^{-1}$.
\end{proof}

\subsection{The global domain}\label{YAMdC3X}
We now show that the factors $\Delta_f$ and $\Lambda_f$ are global functions and that the rational target lifts to $G_D$ on the whole open set $\{\Delta\Lambda\ne0\}$.

\begin{lemma}\label{YAMPHnZ}
The local functions $\Delta_f$ and $\Lambda_f$ glue to holomorphic functions $\Delta$ and $\Lambda$ on $T^*\CP^2$, polynomial along the fibres. On $\mathcal N$,
\begin{align}\label{YAM4H5A}
 F(Z_F(z,\zeta))=F(z)\,\Delta([z,\zeta]).
\end{align}
If $\Delta\ne0$, then $Z_F\ne0$. In particular, $T_F$ is defined on
\begin{align}\label{YAMikQ2}
 O_F=\{\Delta\Lambda\ne0\}\subset T^*\CP^2,
\end{align}
which contains the zero section.
\end{lemma}

\begin{proof}
In a frame with $z_0=1$, we have $Z_F=(r,ur-fp_v,vr+fp_u)$. On the open set where $fr\ne0$, homogeneity, \eqref{YAMzBms} and \eqref{YAMoRTe} give
\begin{align*}
 \frac{F(Z_F)}{F(z)}=\frac{r^3f(T_F(x,p))}{f(x)}=r^3A_f(x,p/r)=\Delta_f.
\end{align*}
Under $z'=Pz$, $\zeta'=P^{-\mathsf T}\zeta$ and $F'=(\det P)F\circ P^{-1}$, the identity $Z_{F'}(z',\zeta')=PZ_F(z,\zeta)$ gives
\begin{align*}
 \frac{F'(Z_{F'}(z',\zeta'))}{F'(z')}=\frac{F(Z_F(z,\zeta))}{F(z)},
\end{align*}
and the left-hand side is invariant under the $\C^*$-action. On the overlap of two cotangent charts, the polynomials $\Delta_f$ and $\Delta_{f'}$ therefore agree on the set where $F(z)\ne0$ and $rr'\ne0$. This set is dense in the overlap, since none of these functions vanishes identically there and $r$ and $r'$ equal $1$ on the zero section. By the identity principle, the $\Delta_f$ glue to a function $\Delta$, and \eqref{YAM4H5A} holds everywhere by continuity. The transition functions of $T^*\CP^2$ are linear on the fibres, so they preserve fibrewise homogeneous components. By Lemma \ref{YAMNvDM}, $\Lambda_f=1+\frac13[\Delta_f]_{(2)}$, so the $\Lambda_f$ glue as well.

If $Z_F=0$ at a point with $z_0=1$, the first coordinate gives $r=0$, so $p\ne0$, and the other two give $fJp=0$, hence $f=0$. Then $\Delta=r^2(1-2\rho)=0$ by \eqref{YAMNZkj}. On the zero section, $\Delta=\Lambda=1$.
\end{proof}

\begin{theorem}\label{YAMlyrB}
The map $(\tau,T_F):O_F\to X^2$ has a unique lift to the blow-up $B$ of $\delta(D)$, and it induces a biholomorphism
\begin{align*}
 I:O_F\overset{\sim}{\longrightarrow}G_F\subset G_D,\qquad \beta\circ I=(\tau,T_F),
\end{align*}
onto an open subset $G_F$ that contains the units and is invariant under inversion. Transporting the local restriction of $G_D$ to $G_F$ gives a local holomorphic symplectic groupoid on $O_F$ with source $\tau$, target $T_F$, symplectic form $\Omega^\dir=I^*\Omega_\pi$ and inversion
\begin{align*}
 \iota([z,\zeta])=\bigl[Z_F(z,\zeta),-\zeta/\Lambda([z,\zeta])\bigr].
\end{align*}
In every projective affine chart, it is the local groupoid of Theorem \ref{YAMCa05}.
\end{theorem}

\begin{proof}
Let $h=(\tau,T_F)$. Any two points of $\CP^2$ lie in a common projective affine chart: choose a linear form $\ell$ that does not vanish on representatives of either point, and a frame in which $\ell$ is the first coordinate. In such a chart $U_\ell$, with coefficient $f_\ell$, the normalized first coordinate of $Z_F$ at a point $(x,p)$ with $x,T_F(x,p)\in U_\ell$ is $r=\ell(Z_F)/\ell(z)\ne0$. On $h^{-1}(U_\ell^2)$, the formulas \eqref{YAMPw7X} and \eqref{YAMUE8e} give
\begin{align*}
 h^{-1}\Ish_Z\cdot\Osh_{O_F}=\bigl(f(x),\,u(y)-u(x),\,v(y)-v(x)\bigr)=\Bigl(f(x),-\frac{f(x)p_v}{r},\frac{f(x)p_u}{r}\Bigr)=(f(x)),
\end{align*}
where $y=T_F(x,p)$ and $f=f_\ell$. The generator $f(x)$ is a non-zero-divisor, since $\tau$ is a submersion and $f$ vanishes on no open subset of $U_\ell$. These charts cover $O_F$, so $h^{-1}\Ish_Z\cdot\Osh_{O_F}=\tau^{-1}\Ish_D\cdot\Osh_{O_F}$ is locally generated by a non-zero-divisor, and Lemma \ref{YAMNBEj} gives a unique lift $I$.

In the chart \eqref{YAMxgmV}, the lift is $(x,p)\mapsto(x,p/r)$, obtained by dividing the two differences by $f(x)$, so $I=j_\ell\circ\psi_\ell$ on $h^{-1}(U_\ell^2)$, where $j_\ell:H_{f_\ell}\to G_D$ is the chart of Proposition \ref{YAMsuD7}. At the target, $f(y)=f(x)\Delta_f/r^3$ by \eqref{YAMzBms} and \eqref{YAMoRTe}, and $\Delta_f/r^3$ is a unit on $O_F$. Hence $I^{-1}I_s=I^{-1}I_t=I^{-1}\Lsh$, and $I$ takes values in $G_D$ by \eqref{YAMPr5F}. Comparing \eqref{YAMPmET} with \eqref{YAMikQ2} gives $O_F\cap h^{-1}(U_\ell^2)=O_{f_\ell}$, so
\begin{align}\label{YAMlqDF}
 I|_{O_{f_\ell}}=j_\ell\circ\psi_\ell:O_{f_\ell}\overset{\sim}{\longrightarrow}j_\ell(E_{f_\ell}).
\end{align}
If $I(v)=I(w)$, then $v$ and $w$ have the same base point and the same target, and a common projective affine chart for these two points contains both in the domain of \eqref{YAMlqDF}, where $I$ is injective. Hence $I$ is injective, and $G_F=\bigcup_\ell j_\ell(E_{f_\ell})$ is open, contains the units and is invariant under inversion, since each $E_{f_\ell}$ is. The local inverses $\psi_\ell^{-1}j_\ell^{-1}$ agree on overlaps, so $I$ is a biholomorphism onto $G_F$.

Transporting Definition \ref{YAMHZbK} gives the local groupoid and the multiplicativity of $I^*\Omega_\pi$. Three points of $\CP^2$ also lie in a common projective affine chart, so the formulas of Theorem \ref{YAMCa05} describe the multiplication. Finally, $\zeta(Z_F)=0$, so $(Z_F,-\zeta/\Lambda)\in\mathcal N$. Normalizing $Z_F$ by its first coordinate $r$ gives the covector $-r\zeta/\Lambda$, whose fibre coordinates are $-rp/\Lambda$, as in \eqref{YAMR4bi}.
\end{proof}

The symplectic form has an expression in the source chart with no denominator in $r$.

\begin{proposition}\label{YAMX0As}
In a projective affine chart with coefficient $f$, on $O_F\cap T^*U$,
\begin{align}
 \Delta_f\,\Omega_f^\dir={}&-\frac{r\mu+f\nu}{6}\,\dd u\wedge\dd v+\Bigl[r\Bigl(1-\frac{2f_up_v}{3}\Bigr)+\frac{fp_v}{3}(f_{uu}p_v-f_{uv}p_u)\Bigr]\dd u\wedge\dd p_u\notag\\
 &+\Bigl[\frac{2f_up_u}{3}\,r-\frac{fp_u}{3}(f_{uu}p_v-f_{uv}p_u)\Bigr]\dd u\wedge\dd p_v+\Bigl[-\frac{2f_vp_v}{3}\,r+\frac{fp_v}{3}(f_{uv}p_v-f_{vv}p_u)\Bigr]\dd v\wedge\dd p_u\notag\\
 &+\Bigl[r\Bigl(1+\frac{2f_vp_u}{3}\Bigr)-\frac{fp_u}{3}(f_{uv}p_v-f_{vv}p_u)\Bigr]\dd v\wedge\dd p_v+f\,\dd p_u\wedge\dd p_v,\label{YAMDluH}
\end{align}
and the Pfaffian of the right-hand side is $-\Delta_f$.
\end{proposition}

\begin{proof}
On $\{r\ne0\}$, substitute $a=p_u/r$ and $b=p_v/r$ in \eqref{YAMsuD6}, with $\dd(p_i/r)=r^{-1}\dd p_i-p_ir^{-2}\dd r$, and multiply by $\Delta_f=r^3A_f$. For the coefficient of $\dd u\wedge\dd v$, the terms in $f_u$ and $f_v$ cancel, and the remaining terms give
\begin{align*}
 -r^3C_f(x,p/r)+r\Bigl(p_v\frac{\partial r}{\partial u}-p_u\frac{\partial r}{\partial v}\Bigr)=-\frac{r\mu}{2}-\frac{f\nu}{6}+\frac{r\mu}{3}=-\frac{r\mu+f\nu}{6},
\end{align*}
using $C_f(x,\xi)=\frac12\partial_\xi^2f+\frac f6\partial_\xi^3f$ and $p_v\frac{\partial\rho}{\partial u}-p_u\frac{\partial\rho}{\partial v}=\frac{\mu}{3}$. The other coefficients are obtained in the same way. Equivalently, on $\{fr\ne0\}$, \eqref{YAMZgCS} gives
\begin{align*}
 fr\,\Delta_f\,\Omega_f^\dir=-r\Delta_f\,\dd u\wedge\dd v+W^u\wedge W^v,
\end{align*}
where $T_F=(T^u,T^v)$ and
\begin{align*}
 W^u=r^2\,\dd T^u=r^2\dd u-r\,\dd(fp_v)+fp_v\,\dd r,\qquad W^v=r^2\,\dd T^v=r^2\dd v+r\,\dd(fp_u)-fp_u\,\dd r,
\end{align*}
since $f(T_F)=f\Delta_f/r^3$. Expanding this identity gives \eqref{YAMDluH} after division by $fr$. The right-hand side of \eqref{YAMDluH} is polynomial, and the left-hand side is holomorphic on $O_F\cap T^*U$ by Theorem \ref{YAMlyrB}. Since $fr$ vanishes on no open subset, the identity holds on $O_F\cap T^*U$. The Pfaffian follows from \eqref{YAM4H59}.
\end{proof}

\begin{remark}\label{YAMEChH}
If $F=0$, the vector field \eqref{YAMZmya} vanishes, $T_F=\tau$ and $\Delta=\Lambda=1$. The rational model is then the whole additive groupoid $T^*\CP^2$, and the comparison with the spray groupoid below is the identity. This case does not arise from a blow-up, since $D=X$ is not a Cartier divisor.
\end{remark}

\begin{example}\label{YAMYHYr}
Corollary \ref{YAMUXXF} describes the isotropy groups of $G_D$ at the points of a plane cubic $D=\{F=0\}$. The isotropy group is $(\C^2,+)$ exactly at the singular points of $D$ and $\C\rtimes\C^*$ at its smooth points. For a smooth cubic, all isotropy groups over $D$ are affine groups. For a nodal or cuspidal cubic, for a conic and a tangent line, or for three concurrent lines, there is exactly one abelian isotropy group. For a conic and a secant line there are two, and for three lines in general position there are three. For a double line and a line, and for a triple line, the isotropy group is abelian at every point of the multiple line.
\end{example}

\section{The spray groupoid and the comparison of the two models}\label{YAM5LJF}

In this section, we solve the flow of $V_F$ by quadrature, identify the spray groupoid of Cabrera, M\u{a}rcu\c{t} and Salazar with a neighbourhood of the units of $G_D$, compare it with the rational model, and prove Theorem \ref{YAMhs0g}.

\subsection{The flow of the spray}\label{YAM0g2n}
We work in a projective affine chart with coefficient $f$, with the vector field \eqref{YAM9gy4} and the polynomial \eqref{YAMCu6h}. The vector field vanishes on the zero section. By local existence and holomorphic dependence on initial conditions, every point of the zero section has a neighbourhood of initial conditions on which the flow is defined for $t$ in a complex neighbourhood of $[0,1]$. No completeness of $V_F$ is used.

Fix a real number $R>1$. Near each point $(x_0,0)$, we may require that
\begin{align*}
 |k|<R\ \Longrightarrow\ a_{x,p}(k)\in D(1,\tfrac12)\ \text{and}\ x+f(x)kJp\in U,
\end{align*}
where $D(1,\frac12)$ is the disc of radius $\frac12$ centred at $1$. On this disc, we use the branch of the logarithm with $\log1=0$ and set $a^\nu=\exp(\nu\log a)$ for $\nu\in\C$. After shrinking the neighbourhood of $(x_0,0)$, the solution of the equation below starting at $k=0$ remains in the disc $|k|<R$ for $t$ in a complex neighbourhood of $[0,1]$, since it equals $t$ for $p=0$. All powers and quadratures in this section use these choices. In particular,
\begin{align*}
 Q_{x,p}(k)=\int_0^ka_{x,p}(\sigma)^{-2/3}\,\dd\sigma
\end{align*}
is a holomorphic primitive on the disc $|k|<R$.

\begin{theorem}\label{YAMRFRu}
Let $k_t(x,p)$ be the solution of
\begin{align}\label{YAMoa9f}
 \dot k_t=a_{x,p}(k_t)^{2/3},\qquad k_0=0.
\end{align}
The flow of $V_f$ is
\begin{align}\label{YAM4DPv}
 \Phi_t(x,p)=\Bigl(x+f(x)k_t(x,p)Jp,\ a_{x,p}\bigl(k_t(x,p)\bigr)^{-1/3}p\Bigr).
\end{align}
The solution is holomorphic in $(x,p,t)$ near the zero section and $[0,1]$. It satisfies $k_t(x,0)=t$ and
\begin{align}\label{YAMAIY1}
 t=\int_0^{k_t(x,p)}a_{x,p}(\sigma)^{-2/3}\,\dd\sigma.
\end{align}
\end{theorem}

\begin{proof}
For $p=0$, we have $a_{x,0}=1$ and $k_t=t$. Equation \eqref{YAMoa9f} is a holomorphic equation depending holomorphically on $(x,p)$, so existence, uniqueness and compactness of $[0,1]$ give a holomorphic solution on the domain described above. On this domain,
\begin{align*}
 \frac{\dd}{\dd t}Q_{x,p}(k_t)=a_{x,p}(k_t)^{-2/3}\,\dot k_t=1,\qquad Q_{x,p}(k_0)=0,
\end{align*}
which proves \eqref{YAMAIY1}. Write $a=a_{x,p}$, $y_t=x+f(x)k_tJp$ and $p_t=a(k_t)^{-1/3}p$. By \eqref{YAMF8DK},
\begin{align*}
 \dot y_t&=f(x)\,a(k_t)^{2/3}Jp=f(x)a(k_t)\,J\bigl(a(k_t)^{-1/3}p\bigr)=f(y_t)\,Jp_t,\\
 \dot p_t&=-\frac{a'(k_t)\,\dot k_t}{3a(k_t)^{4/3}}\,p=-\frac{a'(k_t)}{3a(k_t)^{2/3}}\,p=-\frac13\bigl(\partial_{p_t}f\bigr)(y_t)\,p_t=\rho_{y_t}(p_t)\,p_t,
\end{align*}
since $\partial_{p_t}f=a(k_t)^{-1/3}\partial_pf$ by linearity in $p$. These are the equations of \eqref{YAM9gy4} with the initial condition $(x,p)$, and uniqueness of integral curves gives \eqref{YAM4DPv}.
\end{proof}

Along a trajectory, $f(y_t)=f(x)a(k_t)$ with $a(k_t)\ne0$, so the trajectories starting over $\{f\ne0\}$ stay over $\{f\ne0\}$.

\subsection{Spray coordinates}\label{YAM22Ql}
We define
\begin{align*}
 \kappa(x,p)=k_1(x,p),\qquad \mathcal K(x,p)=\bigl(x,\mathcal K_x(p)\bigr),\qquad \mathcal K_x(p)=\kappa(x,p)\,p.
\end{align*}
By \eqref{YAM4DPv}, $\tau\Phi_1(x,p)=t(\mathcal K(x,p))$, where $t$ is the target of $H_f$. The inverse of $\mathcal K$ is given by quadrature.

\begin{lemma}\label{YAMkwJR}
On a neighbourhood of the zero section, $\mathcal K$ is a biholomorphism onto a neighbourhood of $U\times\{0\}$ in $W_f$, with identity differential along the zero section. Its inverse is
\begin{align*}
 \mathcal K^{-1}(x,\xi)=\bigl(x,S_x(\xi)\,\xi\bigr),\qquad S_x(\xi)=\int_0^1A_f(x,\sigma\xi)^{-2/3}\,\dd\sigma.
\end{align*}
\end{lemma}

\begin{proof}
The identity $a_{x,cp}(k)=a_{x,p}(ck)$ and uniqueness for \eqref{YAMoa9f}, with the branches fixed above, give
\begin{align}\label{YAMhNTr}
 k_t(x,cp)=c^{-1}k_{ct}(x,p),\qquad c\ne0,
\end{align}
whenever both sides are defined. Indeed, both sides vanish at $t=0$, and the right-hand side satisfies $\frac{\dd}{\dd t}c^{-1}k_{ct}(x,p)=a_{x,p}(k_{ct})^{2/3}=a_{x,cp}(c^{-1}k_{ct})^{2/3}$. For $\xi$ small, $c=S_x(\xi)$ is close to $1$, and \eqref{YAMAIY1} gives $Q_{x,\xi}(1)=c$, so $k_c(x,\xi)=1$. By \eqref{YAMhNTr}, $k_1(x,c\xi)=c^{-1}k_c(x,\xi)=c^{-1}$, and hence $\mathcal K_x(c\xi)=c^{-1}c\xi=\xi$. Conversely, if $\xi=\kappa(x,p)p$, the substitution $\theta=\kappa\sigma$ gives
\begin{align*}
 S_x(\xi)=\int_0^1a_{x,p}(\kappa\sigma)^{-2/3}\,\dd\sigma=\frac1\kappa\int_0^\kappa a_{x,p}(\theta)^{-2/3}\,\dd\theta=\frac{Q_{x,p}(k_1)}{\kappa}=\frac1\kappa,
\end{align*}
so $S_x(\xi)\xi=p$. Finally, $\kappa(x,0)=1$, so $D\mathcal K_{(x,0)}=I$.
\end{proof}

Choose a neighbourhood $O$ of the zero section on which $\mathcal K$ is a biholomorphism with $\mathcal K(O)\subset E_f$, and set
\begin{align}\label{YAMhNTs}
 E_V=\mathcal K(O)\cap\iota^{-1}(\mathcal K(O)),\qquad G_V=\mathcal K^{-1}(E_V),
\end{align}
where $\iota$ is the inversion of $H_f$. The open set $E_V$ is invariant under inversion and contains the units. Transporting the local restriction of $H_f$ to $E_V$ by $\mathcal K$ defines a local groupoid on $G_V$. For $\xi=\mathcal K_x(p)$ and $y=x+f(x)J\xi$, its structure maps are
\begin{align}
 s_V(x,p)&=x,& t_V(x,p)&=\tau\Phi_1(x,p),\notag\\
 \varepsilon_V(x)&=(x,0),&\iota_V(x,p)&=\Bigl(y,\mathcal K_y^{-1}\Bigl(-\frac{\xi}{A_f(x,\xi)}\Bigr)\Bigr),\notag\\
 (y,\eta)\cdot_V(x,p)&=\Bigl(x,\mathcal K_x^{-1}\bigl(\xi+A_f(x,\xi)\,\mathcal K_y(\eta)\bigr)\Bigr).\label{YAMJWKU}
\end{align}

\subsection{The spray groupoid}\label{YAMnKsK}
Spray trajectories are cotangent paths in the sense of \cite[\S3.2, (3.2)]{CattaneoFelder2001}, and the local groupoid of Cabrera, M\u{a}rcu\c{t} and Salazar is obtained by developing such paths \cite[(3.19), (3.22) and Theorem 3.8]{CMS2020}. We show that the transported groupoid has the same development.

\begin{proposition}\label{YAMrQJi}
The right Maurer--Cartan form of the local groupoid on $G_V$ is
\begin{align}\label{YAMgYqg}
 \theta_{V,(x,p)}(\delta p)=\frac{D_p\mathcal K_x(\delta p)}{A_f\bigl(x,\mathcal K_x(p)\bigr)}\in T^*_{t_V(x,p)}U,
\end{align}
for vertical vectors $\delta p$. It develops the radial path $t\mapsto(x,tp)$ into the trajectory $\Phi_t(x,p)$, and the multiplication \eqref{YAMJWKU} is the multiplication of the spray groupoid of $V_f$ \cite[Theorem 3.8]{CMS2020}.
\end{proposition}

\begin{proof}
For $g=(x,\xi)\in H_f$, the right translation $R_g:(y,\eta)\mapsto(x,\xi+A_f(x,\xi)\eta)$ is defined on the source fibre over $y=t(g)$, and its differential at the unit $\eta=0$ is $A_f(x,\xi)I_2$. The right Maurer--Cartan form of $H_f$ is therefore $\delta\xi/A_f(x,\xi)$ on vertical vectors, with values in $T^*_yU$, and transport by $\mathcal K$ gives \eqref{YAMgYqg}. It is invertible on every source tangent space. By \eqref{YAMhNTr},
\begin{align}\label{YAMgYqh}
 \mathcal K_x(tp)=k_t(x,p)\,p,\qquad \theta_{V,(x,tp)}(p)=\frac{\dot k_t\,p}{a_{x,p}(k_t)}=a_{x,p}(k_t)^{-1/3}\,p,
\end{align}
and the base point of this covector is $t_V(x,tp)=x+f(x)k_tJp$. Both agree with the flow \eqref{YAM4DPv}.

To compare all vertical directions, let $\theta^{\mathrm{sp}}$ be the realization form of \cite[(3.17)--(3.19)]{CMS2020} of the underlying real Lie algebroid, where a real tangent vector is identified with its $(1,0)$ component. It is a morphism of Lie algebroids over $t_V$, so $\pi_f^\sharp\theta^{\mathrm{sp}}=\dd t_V$ on $\ker\dd\tau$. The form \eqref{YAMgYqg} has the same property, since differentiating $t_V=x+f(x)J\mathcal K_x(p)$ along the fibre gives
\begin{align*}
 \dd_pt_V(\delta p)=f(x)\,J\,D_p\mathcal K_x(\delta p)=f(t_V)\,J\,\theta_V(\delta p),
\end{align*}
by $f(t_V)=f(x)A_f(x,\mathcal K_x(p))$. Over $\tau^{-1}(\{f\ne0\})$, the anchor at $t_V$ is injective, so $\theta^{\mathrm{sp}}=\theta_V$ on vertical vectors there. Both forms are continuous, and $\tau^{-1}(\{f\ne0\})$ is dense by Lemma \ref{YAMd9TH}, so they agree on the common domain. In particular, the realization form is holomorphic there. If $f\equiv0$, the spray and the bracket vanish, and the realization form of the abelian Lie algebroid is the identity, as is \eqref{YAMgYqg}.

For composable $g=(x,p)$ and $h=(y,\eta)$, with $\xi=\mathcal K_x(p)$, consider the path
\begin{align*}
 c_t=\Bigl(x,\mathcal K_x^{-1}\bigl(\xi+A_f(x,\xi)\,\mathcal K_y(t\eta)\bigr)\Bigr).
\end{align*}
By \eqref{YAM7Fx6} applied to $\xi$ and $\mathcal K_y(t\eta)$,
\begin{align}\label{YAMhNTt}
 c_0=g,\qquad \theta_{V,c_t}(\dot c_t)=\frac{A_f(x,\xi)\,\frac{\dd}{\dd t}\mathcal K_y(t\eta)}{A_f(x,\xi)\,A_f\bigl(y,\mathcal K_y(t\eta)\bigr)}=\theta_{V,(y,t\eta)}(\eta),\qquad t_V(c_t)=t_V(y,t\eta).
\end{align}
By \eqref{YAMgYqh}, the right-hand side is the trajectory $\Phi_t(h)$. Compactness of $[0,1]$ ensures that $c_t$ is defined for $t\in[0,1]$ near pairs of units. Since $\theta_V$ is invertible on source tangent spaces, \eqref{YAMhNTt} has a unique solution with $c_0=g$, and its endpoint $c_1=h\cdot_Vg$ is the product defined by development in \cite[(3.22) and Theorem 3.8]{CMS2020}.
\end{proof}

\subsection{Comparison in a chart}\label{YAM9Bkg}
Both coordinate changes $\psi$ and $\mathcal K$ take values in the affine model, and their composition is
\begin{align}\label{YAMRdWw}
 \Theta_f=\psi^{-1}\circ\mathcal K,\qquad \Theta_f(x,p)=\Bigl(x,\frac{\kappa(x,p)}{1-\rho_x(p)\kappa(x,p)}\,p\Bigr).
\end{align}
It fixes the zero section and has identity differential there. Its inverse is
\begin{align*}
 \Theta_f^{-1}(x,b)=\Bigl(x,S_x\Bigl(\frac{b}{1+\rho_x(b)}\Bigr)\frac{b}{1+\rho_x(b)}\Bigr).
\end{align*}

\begin{theorem}\label{YAMnzqw}
Let $O_f^{\,0}=\psi^{-1}(E_V)\subset O_f$, with $E_V$ and $G_V$ as in \eqref{YAMhNTs}, and restrict the rational model of Theorem \ref{YAMCa05} to $O_f^{\,0}$ in the sense of Definition \ref{YAMHZbK}. Then $\Theta_f:G_V\to O_f^{\,0}$ is an isomorphism of local holomorphic symplectic groupoids, and
\begin{align*}
 \Theta_f^*\Omega_f^\dir=\Omega_{V_f},\qquad \Omega_{V_f}=\int_0^1\Phi_t^*\omega_\can\,\dd t.
\end{align*}
In particular, $\tau\circ\Theta_f=\tau$ and $T_F\circ\Theta_f=\tau\circ\Phi_1$.
\end{theorem}

\begin{proof}
The identity $\psi\circ\Theta_f=\mathcal K$ conjugates the two transports of the structure maps of $H_f$, and the domains of multiplication are the inverse images of the same domain in $E_V$. For the target, \eqref{YAMPw7X} and \eqref{YAM4DPv} give $T_F\circ\Theta_f(x,p)=x+f(x)\kappa Jp=\tau\Phi_1(x,p)$.

On $\tau^{-1}(\{f\ne0\})$, the formulas \eqref{YAM4Fz6} and \eqref{YAMK7EG} give $\iota_{V_f}\tau^*\omega=\vartheta$. Indeed, $\tau^*\omega=-\dd u\wedge\dd v/f$ and the horizontal part of $V_f$ is $(-fp_v,fp_u)$, so
\begin{align*}
 \iota_{V_f}\tau^*\omega=-\frac{(-fp_v)\,\dd v-(fp_u)\,\dd u}{f}=p_u\,\dd u+p_v\,\dd v.
\end{align*}
The trajectories stay over $\{f\ne0\}$, and the Cartan formula gives
\begin{align*}
 \frac{\dd}{\dd t}\Phi_t^*\tau^*\omega=\Phi_t^*\bigl(\dd\iota_{V_f}\tau^*\omega\bigr)=\Phi_t^*\dd\vartheta=-\Phi_t^*\omega_\can.
\end{align*}
Integrating from $0$ to $1$ gives $\Omega_{V_f}=\tau^*\omega-t_V^*\omega$. On the other hand, $\Theta_f^*\Omega_f^\dir=\mathcal K^*\Omega_f=\mathcal K^*(s^*\omega-t^*\omega)=\tau^*\omega-t_V^*\omega$ by \eqref{YAMZgCS}. The integral depends holomorphically on the initial conditions by compactness of $[0,1]$. Both forms are holomorphic on $G_V$ and agree on the dense open subset $\tau^{-1}(\{f\ne0\})$, so they agree by Lemma \ref{YAMd9TH}. If $f\equiv0$, all coordinate changes are the identity and the form is $\omega_\can$.
\end{proof}

\begin{corollary}\label{YAMOgGu}
After shrinking the neighbourhoods in Theorem \ref{YAMnzqw}, the inversion of the spray groupoid is
\begin{align*}
 \iota_V=m_{-1}\circ\Phi_1,\qquad m_{-1}(x,p)=(x,-p).
\end{align*}
\end{corollary}

\begin{proof}
By \eqref{YAM79Iq}, $\Phi_t\circ m_{-1}=m_{-1}\circ\Phi_{-t}$. Thus $j=m_{-1}\circ\Phi_1$ satisfies $s_V\circ j=\tau\Phi_1=t_V$ and $t_V\circ j=\tau\Phi_1m_{-1}\Phi_1=\tau m_{-1}\Phi_{-1}\Phi_1=\tau$. On $\{f\ne0\}$, the target $t(x,\xi)=x+f(x)J\xi$ of $H_f$ is injective for fixed source, and transport by $\mathcal K$ gives the same injectivity for $t_V$. Hence the arrows $j(g)$ and $\iota_V(g)$, which have the same source and target, agree when $s(g)\in\{f\ne0\}$. Both are holomorphic on a common neighbourhood of the zero section, and Lemma \ref{YAMd9TH} gives equality. If $f\equiv0$, both inversions are $m_{-1}$.
\end{proof}

\subsection{The global comparison}\label{YAMrL1e}

\begin{theorem}\label{YAMrL1f}
There are an inversion-invariant open neighbourhood $G_0\subset G_F$ of the units and neighbourhoods $G_V$ and $O_F^{\,0}$ of the zero section of $T^*\CP^2$ such that
\begin{align*}
 I:O_F^{\,0}\overset{\sim}{\longrightarrow}G_0,\qquad \mathcal K:G_V\overset{\sim}{\longrightarrow}G_0
\end{align*}
are isomorphisms of local symplectic groupoids. On the domain of Theorem \ref{YAMRFRu} in a projective affine chart $U_\ell$,
\begin{align*}
 \mathcal K(x,p)=j_\ell\bigl(x,\kappa_\ell(x,p)\,p\bigr).
\end{align*}
The local maps $\Theta_{f_\ell}$ glue to $\Theta_F=I^{-1}\circ\mathcal K$, and the diagram
\begin{align}\label{YAMhNTu}
\begin{CD}
 (G_V,\Omega_{V_F}) @>{\Theta_F}>> (O_F^{\,0},\Omega^\dir)\\
 @V{\mathcal K}VV @VV{I}V\\
 (G_0,\Omega_\pi) @= (G_0,\Omega_\pi)
\end{CD}
\end{align}
commutes. In particular, the spray groupoid has source $\tau$, target $\tau\circ\Phi_1$ and symplectic form $\Omega_{V_F}=\int_0^1\Phi_t^*\omega_\can\,\dd t$.
\end{theorem}

\begin{proof}
In each projective affine chart $U_\ell$, choose a neighbourhood of the zero section on which the trajectories of $V_F$ up to time $1$ remain in $T^*U_\ell$. The maps $\mathcal K_\ell(x,p)=j_\ell(x,\kappa_\ell(x,p)p)$ are holomorphic and satisfy
\begin{align*}
 s\circ\mathcal K_\ell=\tau,\qquad t\circ\mathcal K_\ell=\tau\circ\Phi_1.
\end{align*}
On the overlap of two such domains, $\mathcal K_\ell$ and $\mathcal K_{\ell'}$ have the same endpoints. Over $X^\circ$, the endpoints determine a unique arrow of $G_D$, since $G_D$ is the pair groupoid there. The set where the source lies in $X^\circ$ is dense in the overlap, by Lemma \ref{YAMd9TH} applied to $\tau$, and $G_D$ is Hausdorff, so $\mathcal K_\ell=\mathcal K_{\ell'}$ on the overlap. The maps therefore glue to a holomorphic map $\mathcal K$ on a neighbourhood $O_1$ of the zero section.

By Lemma \ref{YAMkwJR}, $\mathcal K$ is a local biholomorphism along the zero section. To obtain a single domain of injectivity, equip $T^*\CP^2$ with a Hermitian metric. By compactness of $\CP^2$, there is $\varepsilon_0>0$ such that $\mathcal K$ is a local biholomorphism on the tube of covectors of norm less than $\varepsilon_0$. Suppose that no tube of radius $1/n$ is a domain of injectivity. Then there are $v_n\ne w_n$ of norms less than $1/n$ with $\mathcal K(v_n)=\mathcal K(w_n)$. Since $s\circ\mathcal K=\tau$, they have the same base point, and a subsequence of base points converges to some $x\in\CP^2$. Both sequences then converge to $(x,0)$, which contradicts the injectivity of $\mathcal K$ near $(x,0)$. Hence $\mathcal K$ is a biholomorphism from a tube $O_2$ onto an open subset of $G_D$.

Shrink $O_2$ so that $\mathcal K(O_2)\subset G_F$ and so that the formulas of Proposition \ref{YAMrQJi} and Corollary \ref{YAMOgGu} hold on it, and set
\begin{align*}
 G_0=\mathcal K(O_2)\cap\iota\bigl(\mathcal K(O_2)\bigr),\qquad G_V=(\mathcal K|_{O_2})^{-1}(G_0),\qquad O_F^{\,0}=I^{-1}(G_0).
\end{align*}
Since $G_0$ is invariant under inversion, the local restrictions of $G_D$ to $G_0$ transported by $\mathcal K$ and by $I$ are local groupoids with the same transported domain of multiplication. The identity $\Theta_F=I^{-1}\circ\mathcal K$ gives \eqref{YAMhNTu}, and in each chart $\Theta_F=\psi_\ell^{-1}j_\ell^{-1}j_\ell\mathcal K_\ell=\Theta_{f_\ell}$. Finally, Theorem \ref{YAMnzqw} identifies $\mathcal K^*\Omega_\pi$ in each chart with the restriction of $\Omega_{V_F}$, and Proposition \ref{YAMrQJi} identifies the transported groupoid with the spray groupoid.
\end{proof}

\begin{proof}[\upshape\bfseries Proof of Theorem \ref{YAMhs0g}]
By Lemma \ref{YAMPHnZ}, $\Delta$ and $\Lambda$ are holomorphic on $T^*\CP^2$, polynomial along the fibres and equal to $1$ on the zero section. Part (1) is Theorem \ref{YAMlyrB}. Part (2) is Theorem \ref{YAMrL1f}, with $\Theta_F=I^{-1}\circ\mathcal K$, and $T_F\circ\Theta_F=\tau\circ\Phi_1$ by Theorem \ref{YAMnzqw}.
\end{proof}

\begin{remark}\label{YAMOgGv}
Equip $\CP^2$ with the Fubini--Study form, which is real analytic. By \cite[Theorem C]{Mayrand2022}, there is a hyperk\"ahler structure on a neighbourhood of the units in the symplectic realization $(G_D,\Omega_\pi,s)$. The isomorphisms $I$ and $\Theta_F$ provide explicit cotangent coordinates for any such structure. They give neither an extension of the metric to all of $G_D$ nor a completeness result, which require a study of the metric beyond its germ.
\end{remark}

\section{Coincidence of the two models}\label{YAM3hBG}

In this section, we prove Theorem \ref{YAM7wZy}. The isomorphism $\Theta_F$ of Theorem \ref{YAMhs0g} does not imply that the two models are equal in the same cotangent coordinates. We first show that they move along the same lines, then compute the first term in which their parametrizations differ, and deduce the criterion.

\subsection{Trajectories along lines}\label{YAMhNTv}

\begin{proposition}\label{YAMVGOe}
Let $[z,\zeta]\in T^*\CP^2$ with $\zeta\ne0$. The paths $t\mapsto T_F([z,t\zeta])$ and $t\mapsto\tau\Phi_t([z,\zeta])$ take values in the projective line $\CP(\ker\zeta)$, which contains $[z]$. In a projective affine chart, they are
\begin{align*}
 T_F(x,tp)=x+\frac{tf(x)}{1+t\rho_x(p)}\,Jp,\qquad \tau\Phi_t(x,p)=x+f(x)k_t(x,p)\,Jp.
\end{align*}
\end{proposition}

\begin{proof}
Along the flow of \eqref{YAMZmya}, $\zeta$ is constant and $\zeta(\dot z)=\frac13\zeta(\dd F_z\times\zeta)=0$, so $\zeta(z(t))=\zeta(z)=0$. Similarly, $\zeta(Z_F(z,t\zeta))=\zeta(z)+\frac t3\zeta(\dd F_z\times\zeta)=0$. The chart formulas are \eqref{YAMPw7X}, with $r_x(tp)=1+t\rho_x(p)$, and \eqref{YAM4DPv}.
\end{proof}

The rational model parametrizes these lines by $t/(1+t\rho)$, and the spray by the solution $k_t$ of \eqref{YAMoa9f}.

\subsection{The affine criterion}\label{YAMhNTw}

\begin{theorem}\label{YAMUvfJ}
Let $f\in\C[u,v]$ be a nonzero polynomial of degree at most three. The following conditions are equivalent.
\begin{enumerate}[label=\textup{(\arabic*)}]
\item There are a point of the zero section of $T^*\C^2$ and a local holomorphic Poisson spray $V$ for $\pi_f$ defined near this point such that $\tau\circ\Phi^V_1=T_F$ on a neighbourhood of the point, where $T_F$ is given by \eqref{YAMPw7X}.
\item The polynomial $f\mu_x(p)-6\rho_x(p)^2$ vanishes identically.
\item There are $\alpha,\beta,\gamma\in\C$ such that $f(u,v)=(\alpha u+\beta v+\gamma)^3$.
\item The map $\Theta_f$ is the identity, and the source, target, unit, inversion, multiplication and symplectic form of the two local groupoids coincide as germs along the zero section.
\end{enumerate}
Every spray as in \textup{(1)} is equal to $V_f$ on its domain. Under \textup{(3)}, the flow of $V_f$ is
\begin{align}\label{YAMhNTx}
 \Phi_t(x,p)=\Bigl(x+\frac{tf(x)}{1+t\rho_x(p)}\,Jp,\ \bigl(1+t\rho_x(p)\bigr)p\Bigr).
\end{align}
\end{theorem}

\begin{proof}
We first show that a spray as in (1) is $V_f$. By Lemma \ref{YAMDRET}, after shrinking the neighbourhood to the form $W\times\{|p|<\varepsilon\}$, we have $V=fJp\cdot\frac{\partial}{\partial x}+Y_x(p,p)\cdot\frac{\partial}{\partial p}$, and \eqref{YAM79Iq} with $c=t\in(0,1]$ gives $\tau\Phi_t^V(x,p)=\tau\Phi_1^V(x,tp)$. Under (1), the projected path is therefore
\begin{align*}
 x(t)=T_F(x,tp)=x+\frac{tf(x)}{1+t\rho_x(p)}\,Jp=x+f(x)\bigl(t-t^2\rho_x(p)+t^3\rho_x(p)^2-\cdots\bigr)Jp.
\end{align*}
For a function $\phi$ of $x$, we have $\frac{\dd^n}{\dd t^n}\phi(\tau\Phi^V_t)|_{t=0}=V^n(\phi)$, where $V^n$ is the $n$-fold application of $V$ as a derivation. Applied to the coordinates $x$, this gives $V(x)=fJp$ and
\begin{align*}
 V^2(x)=V(f)\,Jp+f\,J\,V(p)=-3f\rho\,Jp+f\,J\,Y_x(p,p),
\end{align*}
since $V(f)=fJp\cdot\nabla f=f\partial_pf=-3f\rho$. The second derivative of the prescribed path at $t=0$ is $-2f\rho\,Jp$. On the dense open set $\{f\ne0\}$, this gives $Y_x(p,p)=\rho_x(p)p$, and by continuity $V=V_f$ on the whole neighbourhood.

We now compute the third-order obstruction. With $\rho=\rho_x(p)$ and $\mu=\mu_x(p)$, the horizontal part of $V_f$ gives $f\,\partial_p\rho=-\frac13f\partial_p^2f=-\frac13f\mu$, and the vertical part gives $\rho(\rho p)=\rho^2$, by linearity of $\rho$ in $p$. Hence
\begin{align*}
 V_f(f)&=-3f\rho, & V_f(p)&=\rho p, & V_f(\rho)&=\rho^2-\frac{f\mu}{3},
\end{align*}
and
\begin{align*}
 V_f^2(x)&=-3f\rho\,Jp+f\rho\,Jp=-2f\rho\,Jp,\\
 V_f^3(x)&=-2\bigl(V_f(f)\rho+fV_f(\rho)\bigr)Jp-2f\rho\,J\,V_f(p)=2f\Bigl(\rho^2+\frac{f\mu}{3}\Bigr)Jp.
\end{align*}
The third derivative of the prescribed path at $t=0$ is $6f\rho^2\,Jp$. The first and second derivatives agree, and
\begin{align}\label{YAMhNTy}
 \tau\Phi_t(x,p)-T_F(x,tp)=\frac{t^3f(x)}{9}\bigl(f(x)\mu_x(p)-6\rho_x(p)^2\bigr)Jp+O(t^4).
\end{align}
Under (1), the left-hand side vanishes on a neighbourhood of a point of the zero section, so $f\mu-6\rho^2$ vanishes on a nonempty open subset of $\{f\ne0,\ p\ne0\}$. It is a polynomial in $(x,p)$, so it vanishes identically. This proves that (1) implies (2).

We now solve (2). Expanding the polynomial in (2) in $p$ gives
\begin{align*}
 \Bigl(ff_{uu}-\frac23f_u^2\Bigr)p_v^2-2\Bigl(ff_{uv}-\frac23f_uf_v\Bigr)p_up_v+\Bigl(ff_{vv}-\frac23f_v^2\Bigr)p_u^2,
\end{align*}
so (2) is equivalent to
\begin{align}\label{YAMhNTz}
 3ff_{uu}=2f_u^2,\qquad 3ff_{uv}=2f_uf_v,\qquad 3ff_{vv}=2f_v^2.
\end{align}
On a ball on which $f\ne0$, choose a holomorphic cube root $g=f^{1/3}$. For $i,j\in\{u,v\}$,
\begin{align*}
 g_i=\frac{f_i}{3f^{2/3}},\qquad g_{ij}=\frac{3ff_{ij}-2f_if_j}{9f^{5/3}}=0.
\end{align*}
Hence $g=\alpha u+\beta v+\gamma$ on this ball, and the polynomial identity $f=(\alpha u+\beta v+\gamma)^3$ holds on $\C^2$. This proves that (2) implies (3). Conversely, the cube of an affine function satisfies \eqref{YAMhNTz}.

Assume (3), and let $\ell=\alpha u+\beta v+\gamma$. Then $f_u=3\alpha\ell^2$ and $f_v=3\beta\ell^2$, so
\begin{align*}
 \rho_x(p)=\ell(x)^2(\alpha p_v-\beta p_u),\qquad \ell\bigl(x+f(x)kJp\bigr)=\ell(x)-\ell(x)^3k(\alpha p_v-\beta p_u)=\ell(x)\bigl(1-\rho_x(p)k\bigr).
\end{align*}
Hence $f(x+f(x)kJp)=f(x)(1-\rho_x(p)k)^3$, and \eqref{YAMF8DK} gives $a_{x,p}(k)=(1-\rho_x(p)k)^3$. The solution of \eqref{YAMoa9f} is
\begin{align*}
 k_t=\frac{t}{1+t\rho_x(p)},\qquad \text{since}\quad \dot k_t=\frac{1}{(1+t\rho_x(p))^2}=\bigl(1-\rho_x(p)k_t\bigr)^2,
\end{align*}
and $\kappa=1/(1+\rho_x(p))$. Formula \eqref{YAM4DPv} gives \eqref{YAMhNTx}, since $a(k_t)^{-1/3}=(1-\rho k_t)^{-1}=1+t\rho$. Formula \eqref{YAMRdWw} gives
\begin{align*}
 \frac{\kappa}{1-\rho\kappa}=\frac{1/(1+\rho)}{1-\rho/(1+\rho)}=1,
\end{align*}
so $\Theta_f=\id$, and Theorem \ref{YAMnzqw} proves (4). Finally, (4) implies (1) with $V=V_f$, since $T_F\circ\Theta_f=\tau\circ\Phi_1$.
\end{proof}

\subsection{The projective criterion}\label{YAMhNU0}

\begin{proof}[\upshape\bfseries Proof of Theorem \ref{YAM7wZy}]
Assume that $T_F=\tau\circ\Phi_1$ on a neighbourhood of a point of the zero section, and choose a standard chart $U_i$ of \eqref{YAMIoEL} containing its base point. The coefficient $f_i$ is a nonzero polynomial of degree at most three, and $V_F$ is a Poisson spray, so Theorem \ref{YAMUvfJ} gives $f_i=\ell^3$ for an affine function $\ell$. Homogenizing, and absorbing the sign of the chart into a cube root of $-1$, gives $F=L^3$ for a linear form $L$.

Conversely, let $F=L^3$. Then $\frac13\dd F_z=L(z)^2\,\dd L$, and the homogeneous spray \eqref{YAMZmya} is
\begin{align*}
 \dot z=L(z)^2\,(\dd L\times\zeta),\qquad \dot\zeta=0.
\end{align*}
Along it, $\frac{\dd}{\dd t}L(z)=L(z)^2\,\dd L(\dd L\times\zeta)=0$, so the right-hand side is constant and
\begin{align*}
 z(t)=z+t\,L(z)^2\,(\dd L\times\zeta).
\end{align*}
At $t=1$, this is $Z_F(z,\zeta)$, so $T_F=\tau\circ\Phi_1$ wherever both are defined, in particular on a neighbourhood of the zero section. In every standard chart, $f_i$ is the cube of an affine function, so Theorem \ref{YAMUvfJ} gives $\Theta_{f_i}=\id$, and Theorem \ref{YAMrL1f} gives $\Theta_F=\id$ and the coincidence of the two local groupoids.
\end{proof}

The proof also shows that a local holomorphic Poisson spray whose target agrees with $T_F$ near one point of the zero section is $V_F$ near that point, and that $F$ is then a triple line.

\begin{corollary}\label{YAMhNU1}
In the projective space of plane cubics, the locus of $[F]$ for which the two models coincide is the Veronese surface
\begin{align*}
 \nu_3\bigl(\CP((\C^3)^*)\bigr)\subset\CP\bigl(\operatorname{Sym}^3(\C^3)^*\bigr)\simeq\CP^9,\qquad [L]\longmapsto[L^3].
\end{align*}
It is a smooth surface of codimension seven.
\end{corollary}

\begin{proof}
By Theorem \ref{YAM7wZy}, the locus is the image of $\nu_3$. Write $L=a_0z_0+a_1z_1+a_2z_2$. In $L^3$, the coefficient of $z_i^3$ is $a_i^3$ and the coefficient of $z_i^2z_j$ is $3a_i^2a_j$. In the chart $a_i\ne0$, the ratios
\begin{align*}
 \frac{[z_i^2z_j]L^3}{3\,[z_i^3]L^3}=\frac{a_j}{a_i},\qquad j\ne i,
\end{align*}
give a regular inverse of $\nu_3$ on the image, which is the graph of the monomials of degree at most three in the two ratios $a_j/a_i$. These charts cover the image, which is closed since $\CP^2$ is proper. Hence $\nu_3$ is a closed embedding, and its image is isomorphic to $\CP^2$. Finally, $\dim\operatorname{Sym}^3(\C^3)^*=\binom53=10$, so the codimension is $9-2=7$.
\end{proof}

\begin{example}\label{YAMhNU2}
Let $F=\frac13(z_0^3+z_1^3+z_2^3)$. Then $f=\frac13(1+u^3+v^3)$, $f_u=u^2$, $f_v=v^2$, $f_{uu}=2u$, $f_{vv}=2v$ and $f_{uv}=0$, so $\mu=2up_v^2+2vp_u^2$ and $\rho=\frac13(u^2p_v-v^2p_u)$. Hence
\begin{align*}
 f\mu-6\rho^2=\frac23\Bigl[u(1+v^3)\,p_v^2+2u^2v^2\,p_up_v+v(1+u^3)\,p_u^2\Bigr].
\end{align*}
This expression equals $\frac23$ at $(u,v,p_u,p_v)=(1,0,0,1)$, and \eqref{YAMhNTy} shows that the two models of the Fermat cubic are isomorphic but do not coincide in the same cotangent coordinates.
\end{example}

\bibliographystyle{amsplain}
\bibliography{poisson}

@article{MPS2025,
  author = {Matviichuk, Mykola and Pym, Brent and Schedler, Travis},
  title = {Holonomic {P}oisson geometry of {H}ilbert schemes},
  journal = {Geom. Topol.},
  volume = {29},
  number = {4},
  year = {2025},
  pages = {2047--2103},
  doi = {10.2140/gt.2025.29.2047}
}

@incollection{CattaneoFelder2001,
  author = {Cattaneo, Alberto S. and Felder, Giovanni},
  title = {Poisson sigma models and symplectic groupoids},
  booktitle = {Quantization of singular symplectic quotients},
  editor = {Landsman, N. P. and Pflaum, M. and Schlichenmaier, M.},
  series = {Progr. Math.},
  volume = {198},
  publisher = {Birkh\"auser},
  address = {Basel},
  year = {2001},
  pages = {61--93},
  doi = {10.1007/978-3-0348-8364-1_4}
}

@article{GL2014,
  author = {Gualtieri, Marco and Li, Songhao},
  title = {Symplectic groupoids of log symplectic manifolds},
  journal = {Int. Math. Res. Not. IMRN},
  year = {2014},
  number = {11},
  pages = {3022--3074},
  doi = {10.1093/imrn/rnt024}
}

@article{GLP2018,
  author = {Gualtieri, Marco and Li, Songhao and Pym, Brent},
  title = {The {S}tokes groupoids},
  journal = {J. Reine Angew. Math.},
  volume = {739},
  year = {2018},
  pages = {81--119},
  doi = {10.1515/crelle-2015-0057}
}

@article{CMS2020,
  author = {Cabrera, Alejandro and M\u{a}rcu\c{t}, Ioan and Salazar, Mar\'{\i}a Amelia},
  title = {On local integration of {L}ie brackets},
  journal = {J. Reine Angew. Math.},
  volume = {760},
  year = {2020},
  pages = {267--293},
  doi = {10.1515/crelle-2018-0011}
}

@article{CMS2022,
  author = {Cabrera, Alejandro and M\u{a}rcu\c{t}, Ioan and Salazar, Mar\'{\i}a Amelia},
  title = {Local formulas for multiplicative forms},
  journal = {Transform. Groups},
  volume = {27},
  number = {2},
  year = {2022},
  pages = {371--401},
  doi = {10.1007/s00031-020-09607-y}
}

@article{CM2011,
  author = {Crainic, Marius and M\u{a}rcu\c{t}, Ioan},
  title = {On the existence of symplectic realizations},
  journal = {J. Symplectic Geom.},
  volume = {9},
  number = {4},
  year = {2011},
  pages = {435--444},
  doi = {10.4310/jsg.2011.v9.n4.a2}
}

@article{BX2022,
  author = {Broka, Damien and Xu, Ping},
  title = {Symplectic realizations of holomorphic {P}oisson manifolds},
  journal = {Math. Res. Lett.},
  volume = {29},
  number = {4},
  year = {2022},
  pages = {903--944},
  doi = {10.4310/MRL.2022.v29.n4.a1}
}

@article{Mayrand2022,
  author = {Mayrand, Maxence},
  title = {Hyperk\"ahler metrics near {L}agrangian submanifolds and symplectic groupoids},
  journal = {J. Reine Angew. Math.},
  volume = {782},
  year = {2022},
  pages = {197--218},
  doi = {10.1515/crelle-2021-0059}
}

@article{CDW1987,
  author = {Coste, Alain and Dazord, Pierre and Weinstein, Alan},
  title = {Groupo\"{\i}des symplectiques},
  journal = {Publ. D\'ep. Math. Nouvelle S\'er. A},
  number = {2A},
  year = {1987},
  pages = {1--62}
}

@book{Fischer1976,
  author = {Fischer, Gerd},
  title = {Complex analytic geometry},
  series = {Lecture Notes in Math.},
  volume = {538},
  publisher = {Springer-Verlag},
  address = {Berlin-New York},
  year = {1976},
  doi = {10.1007/BFb0080338}
}

@article{Serre1956,
  author = {Serre, Jean-Pierre},
  title = {G\'eom\'etrie alg\'ebrique et g\'eom\'etrie analytique},
  journal = {Ann. Inst. Fourier (Grenoble)},
  volume = {6},
  year = {1956},
  pages = {1--42},
  doi = {10.5802/aif.59}
}

@misc{Stacks,
  author = {{The Stacks project authors}},
  title = {The {S}tacks project},
  howpublished = {\url{https://stacks.math.columbia.edu}},
  year = {2026}
}

@article{Weinstein1987,
  author = {Weinstein, Alan},
  title = {Symplectic groupoids and {P}oisson manifolds},
  journal = {Bull. Amer. Math. Soc. (N.S.)},
  volume = {16},
  number = {1},
  year = {1987},
  pages = {101--104},
  doi = {10.1090/S0273-0979-1987-15473-5}
}

@article{Karasev1987,
  author = {Karasev, M. V.},
  title = {Analogues of the objects of {L}ie group theory for nonlinear {P}oisson brackets},
  journal = {Math. USSR-Izv.},
  volume = {28},
  number = {3},
  year = {1987},
  pages = {497--527},
  doi = {10.1070/IM1987v028n03ABEH000895}
}

@article{CF2004,
  author = {Crainic, Marius and Fernandes, Rui Loja},
  title = {Integrability of {P}oisson brackets},
  journal = {J. Differential Geom.},
  volume = {66},
  number = {1},
  year = {2004},
  pages = {71--137},
  doi = {10.4310/jdg/1090415030}
}

@article{LSX2009,
  author = {Laurent-Gengoux, Camille and Sti\'enon, Mathieu and Xu, Ping},
  title = {Integration of holomorphic {L}ie algebroids},
  journal = {Math. Ann.},
  volume = {345},
  number = {4},
  year = {2009},
  pages = {895--923},
  doi = {10.1007/s00208-009-0388-7}
}

@article{Pym2018,
  author = {Pym, Brent},
  title = {Constructions and classifications of projective {P}oisson varieties},
  journal = {Lett. Math. Phys.},
  volume = {108},
  number = {3},
  year = {2018},
  pages = {573--632},
  doi = {10.1007/s11005-017-0984-5}
}

@article{Bottacin1998,
  author = {Bottacin, Francesco},
  title = {Poisson structures on {H}ilbert schemes of points of a surface and integrable systems},
  journal = {Manuscripta Math.},
  volume = {97},
  number = {4},
  year = {1998},
  pages = {517--527},
  doi = {10.1007/s002290050118}
}

@article{GarmendiaMiranda2026,
  author = {Garmendia, Alfonso and Miranda, Eva},
  title = {E-structures and almost regular {P}oisson manifolds},
  journal = {J. Inst. Math. Jussieu},
  volume = {25},
  number = {3},
  year = {2026},
  pages = {1517--1553},
  doi = {10.1017/S1474748026101595}
}

@article{LiRupel2020,
  author = {Li, Songhao and Rupel, Dylan},
  title = {Symplectic groupoids for cluster manifolds},
  journal = {J. Geom. Phys.},
  volume = {154},
  year = {2020},
  pages = {103688},
  doi = {10.1016/j.geomphys.2020.103688}
}

\end{document}